\documentclass[11pt,a4paper]{article}
\usepackage[round,authoryear,comma]{natbib}
\usepackage{optimstyle}
\usepackage{tabularx,pifont,calc,fontawesome5,placeins}

\newcommand{\R}{\mathbb R}
\newcommand{\E}{\mathbb E}
\providecommand{\Prob}{}\renewcommand{\Prob}{\mathbb P}
\newcommand{\F}{\mathcal F}
\newcommand{\ip}[2]{\langle #1,#2\rangle}
\newcommand{\norm}[1]{\lVert#1\rVert}
\newcommand{\one}{\mathbf 1}

\DeclareMathOperator{\KL}{KL}

\newcommand{\method}[1]{\textcolor{optimGreen}{\texttt{#1}}}

\newcolumntype{P}[1]{>{\raggedright\arraybackslash}p{#1}}
\newcolumntype{Y}{>{\raggedright\arraybackslash}X}
\newcommand{\yes}{\textcolor{green!55!black}{\ding{51}}}
\newcommand{\no}{\textcolor{red!80!black}{\ding{55}}}

\setlist[itemize]{label=$\vartriangleright$}
\newcommand{\by}[2]{\mathrel{\underset{#2}{#1}}}

\algrenewcommand\algorithmicrequire{\textbf{Input:}}
\algrenewcommand\algorithmicensure{\textbf{Output:}}
\algrenewcommand\algorithmicfor{\textbf{for}}
\algrenewcommand\algorithmicwhile{\textbf{while}}
\algrenewcommand\algorithmicdo{\textbf{do}}
\algrenewcommand\algorithmicend{\textbf{end}}
\algrenewcommand\algorithmicif{\textbf{if}}
\algrenewcommand\algorithmicthen{\textbf{then}}
\algrenewcommand\algorithmicelse{\textbf{else}}
\algrenewcommand\algorithmicreturn{\textbf{return}}
\BeforeBeginEnvironment{theorem}{\Needspace{6\baselineskip}}
\BeforeBeginEnvironment{lemma}{\Needspace{6\baselineskip}}
\BeforeBeginEnvironment{proposition}{\Needspace{6\baselineskip}}
\BeforeBeginEnvironment{definition}{\Needspace{6\baselineskip}}
\BeforeBeginEnvironment{assumption}{\Needspace{6\baselineskip}}
\pretocmd{\subsection}{\Needspace{8\baselineskip}}{}{}

\renewcommand{\optimtitlefont}{\fontsize{16}{21}\selectfont\bfseries\boldmath}
\title{Descending Everest, Part IV\texorpdfstring{\\[3pt]}{: }
Oracle Complexity of Convex\texorpdfstring{\\}{ }
Stochastic Optimization\texorpdfstring{\\}{ }
under \texorpdfstring{$(L_0,L_1)$}{(L0,L1)}-Smoothness\texorpdfstring{\thanks{The Russian version of this paper will be available at \url{https://github.com/chitoraphelion/descending-everest-with-first-order-oracles}.}}{}}
\author{%
  Mikhail Rudomanov\thanks{MIRAI, Moscow Independent Research Institute of Artificial Intelligence, Moscow, Russia. \email{rudomanov.ma@phystech.edu}.}\,\thanks{Equal contribution.}\quad
  Ivan Fomin\thanks{MIRAI, Moscow Independent Research Institute of Artificial Intelligence, Moscow, Russia. \email{fomin.ivan@phystech.edu}.}\,\footnotemark[3]\quad
  Alexander V. Gasnikov\thanks{Innopolis University, Innopolis, Russia; \email{gasnikov@yandex.ru}.}\quad
  Fedor S. Stonyakin\thanks{V.\,I.~Vernadsky Crimean Federal University, Simferopol, Russia. \email{fedyor@mail.ru}.}}
\date{}

\begin{document}
\begingroup
\makeatletter
\renewcommand{\@fnsymbol}[1]{\ensuremath{\ifcase#1\or *\or\spadesuit\or\text{\tiny\faMountain}\or\clubsuit\or\dagger\or\ddagger\fi}}
\let\origmakefntext\@makefntext
\long\def\@makefntext#1{\rightskip\z@\@plus3em\relax\origmakefntext{#1}}
\makeatother
\maketitle
\endgroup
\hypersetup{pdftitle={Descending Everest, Part IV: Oracle Complexity of Convex Stochastic Optimization under (L0,L1)-Smoothness},pdfauthor={Mikhail Rudomanov, Ivan Fomin, Alexander V. Gasnikov, Fedor S. Stonyakin}}

\begin{abstract}
We study the minimization of a convex $(L_0,L_1)$-smooth function on $\R^d$
using unbiased stochastic gradients, each computed from a fresh independent sample.
We assume only an upper bound $R$ on the distance from the starting point to
a minimizer, so the initial optimality gap can be exponentially large in $L_1R$.
The goal is to find a point with optimality gap at most $\varepsilon$ with probability
at least $1-\delta$. We show that if the norm of the stochastic gradient error has a
sub-Gaussian tail with parameter~$\sigma$, the optimal number of oracle calls, up to
absolute constants, is
\[
 \sqrt{\frac{L_0R^2}{\varepsilon}}+L_1R+\frac{\sigma^2R^2}{\varepsilon^2}\log\frac1\delta
\]
with no extra logarithmic factors. A two-stage method attains the upper bound. It takes
constant-length steps along the normalized stochastic gradient and then switches to an
accelerated stochastic similar triangles method. The lower bound holds for arbitrary
randomized methods. The geometric terms carry over from Part I of the series, and a
one-dimensional family of problems yields the statistical term.
For noise with a finite central moment of order $p\in(1,2]$, when the failure probability
is not too small, the statistical term becomes
$(\sigma_pR/\varepsilon)^{p/(p-1)}\log(1/\delta)$. For noise with a symmetric density
whose expectation may be undefined, we obtain an upper bound of the same form by taking
the coordinatewise median of several oracle responses.
\end{abstract}

\begin{tcolorbox}[
  optimbox,
  colback=optimBlue!3!white,
  colframe=optimBlue!40!white,
  borderline west={1.4pt}{0pt}{optimBlue},
  top=7pt,bottom=7pt
]
\small
\noindent\textbf{Use of language models.}\enspace
The authors used \textit{ChatGPT} models in deriving the theoretical results of this work
and in preparing and typesetting the manuscript. The authors personally edited and checked
every line of the paper, including every statement, proof, and calculation. The authors
alone take responsibility for the correctness of all mathematical statements, proofs,
and conclusions.
\end{tcolorbox}

\section{Introduction}\label{sec:intro}

We consider the unconstrained convex optimization problem
\[
 f(x)\to\min_{x\in\R^d},
\]
where $f:\R^d\to\R$ is a convex $(L_0,L_1)$-smooth function that attains its minimum
$f^\ast$ at $x^\ast$. The only information about the starting point $x^0$ is an upper
bound $R$ on its distance to a minimizer, $\norm{x^0-x^\ast}\le R$. The method obtains
all information about the function from a stochastic oracle. Given a query $x$, the
oracle returns a random vector $g(x,\xi)$ with $\E g(x,\xi)=\nabla f(x)$, using a fresh
independent sample $\xi$ on each call. We call $\hat x$ an $(\varepsilon,\delta)$-solution if
$\Prob\{f(\hat x)-f^\ast\le\varepsilon\}\ge1-\delta$
$\Prob\{f(\hat x)-f^\ast\le\varepsilon\}\ge1-\delta$
\citep[see Definition~1]{nesterovvial2008confidence}. We seek the smallest number of
oracle calls sufficient to find an $(\varepsilon,\delta)$-solution for every problem in the class.

For a convex $L$-smooth function with a stochastic oracle whose error is sub-Gaussian
with scale $\sigma$, the AC-SA (Accelerated Stochastic Approximation) method
\citep[Theorem~2(b)]{lan2012optimal}, run on the ball $B(x^0,R)$ with a stepsize chosen
using $\delta$, finds an $(\varepsilon,\delta)$-solution in
\[
 O\Bigl(\sqrt{\frac{LR^2}{\varepsilon}}+\frac{\sigma^2R^2}{\varepsilon^2}\log\frac1\delta\Bigr)
\]
oracle calls \citep[see also][]{gasnikov2016stochastic,gasnikov2018universal}.
Both terms are optimal up to multiplicative constants. The first equals the oracle
complexity of minimizing a convex function with an $L$-Lipschitz gradient using exact
gradients \citep{nemirovski1983problem}, with the classical linear-span lower bound
stated in \citet[Theorem~2.1.7]{nesterov2018lectures}. The statistical term is classical
\citep[see, e.g.,][\S6.2]{bubeck2015convex}. It is necessary even in one dimension,
including its $\log(1/\delta)$ factor (Theorem~\ref{thm:lower-stat}).

We study the broader class of $(L_0,L_1)$-smooth functions. For twice continuously
differentiable convex functions, this class is defined by the condition
\[
 0\preceq\nabla^2f(x)\preceq\bigl(L_0+L_1\norm{\nabla f(x)}\bigr)I ,
\]
and reduces to the class of $L_0$-smooth functions when $L_1=0$.
This condition was introduced to explain the success of gradient clipping in training
neural networks \citep{zhang2019gradient,zhang2020improved}. In this class, the distance
to a minimizer gives no quadratic bound on the initial optimality gap. Even when
$\norm{x^0-x^\ast}\le R$, the gap $f(x^0)-f^\ast$ can be as large as
$(L_0/L_1^2)(e^{L_1R}-1-L_1R)$ \citep[Lemma~A.2]{rudomanov2026everest}.
Part I of the series \citep{rudomanov2026everest} showed that with exact gradients,
the oracle complexity of this class is $\sqrt{L_0R^2/\varepsilon}+L_1R$ up to a logarithmic
factor in the upper bound. The lower bound has no logarithmic factors. This paper
establishes the oracle complexity of the same class under a stochastic oracle.

\paragraph{Notation.}
We write $\norm{\cdot}$ for the Euclidean norm of a vector and the spectral norm of a
matrix, $[x,y]$ for the segment with endpoints $x,y\in\R^d$, $B(x,r)$ for the closed
ball of radius $r$ centered at $x$, $\Pi_Q$ for the Euclidean projection onto a closed
convex set $Q$, $e_i$ for the $i$th standard basis vector, and $\one$ for the all-ones
vector. The logarithm is natural. We use $c,C>0$ for absolute constants whose values
may change from line to line. Subscripts indicate parameter dependence, as in $c_p$ or
$C_{p,a}$. The notation $O(\cdot)$, $\Omega(\cdot)$, and $\Theta(\cdot)$ hides absolute
constants, with subscripts as in $O_a$, $\Omega_p$, and $\Theta_{p,a}$ indicating dependence
on the corresponding parameters. The notation $\widetilde O(\cdot)$ also hides logarithmic factors.

\paragraph{Main result.}
Suppose the norm of the stochastic gradient error has a sub-Gaussian tail with parameter
$\sigma$ (Assumption~\ref{asm:light}). We show that for $0<\delta\le1/4$ and
$4\varepsilon\le L_0R^2$, the smallest number of oracle calls
$\mathcal T^\ast(\varepsilon,\delta)$ sufficient to find an $(\varepsilon,\delta)$-solution
for every function in the class in every dimension satisfies
\begin{equation}\label{eq:intro-main}
 1+\mathcal T^\ast(\varepsilon,\delta)
 =\Theta\Bigl(1+\sqrt{\frac{L_0R^2}{\varepsilon}}+L_1R
 +\frac{\sigma^2R^2}{\varepsilon^2}\log\frac e\delta\Bigr)
\end{equation}
with absolute constants (Theorem~\ref{thm:main}). The upper bound holds for every
$\varepsilon>0$. The lower bound applies to arbitrary randomized methods that can query
the gradient at any point and return any point. Both bounds are free of extra logarithmic
factors. The terms from the smooth case retain their form. Traversing the large-gradient
regime costs $L_1R$ calls, and the bound has no dependence on the initial optimality gap,
even through a logarithm.

For $\sigma=0$, we obtain the tight bound $\Theta\bigl(1+\sqrt{L_0R^2/\varepsilon}+L_1R\bigr)$
without logarithmic factors for exact gradients and arbitrary randomized methods. The
lower bound is from Part I \citep[Theorem~4.10]{rudomanov2026everest}.

\paragraph{Heavy tails.}
If the stochastic gradient error has only a finite central moment of order $p\in(1,2]$,
$\E\norm{g(x,\xi)-\nabla f(x)}^p\le\sigma_p^p$, and the failure probability is bounded
below by an inverse polynomial in the problem parameters (condition~\eqref{eq:moderate}),
the optimal number of oracle calls is of order
\[
 1+\mathcal T^\ast_p(\varepsilon,\delta)
 =\Theta_{p,a}\Bigl(1+\sqrt{\frac{L_0R^2}{\varepsilon}}+L_1R
 +\Bigl(\frac{\sigma_pR}{\varepsilon}\Bigr)^{\frac p{p-1}}\log\frac e\delta\Bigr)
\]
(Theorem~\ref{thm:heavy-moderate}). For $p=3/2$, the exponent is three, so halving
$\varepsilon$ increases the statistical term eightfold.

\paragraph{Noise without moments.}
\citet{puchkin2024breaking} showed that, for noise with a symmetric density, the
coordinatewise median of several independent responses is unbiased and has finite
variance even when the original noise has no expectation, as in the Cauchy distribution.
More generally, our two-stage method only requires a processed oracle with bias at most
$\varepsilon/(32R)$ and a finite second moment (Proposition~\ref{prop:biased}). Taking
the coordinatewise median of a constant number of independent responses recovers the
same dependence on $L_0,L_1,R,\varepsilon,\delta$ as in the light-tailed case
(Theorem~\ref{thm:structured}).

\paragraph{Upper bound.}
The method has two stages (Section~\ref{sec:upper}). The first stage (\method{RAPPEL})
moves the iterates out of the large-gradient regime by taking constant-length steps along
the normalized stochastic gradient. This takes on the order of $L_1R$ calls, and the resulting
optimality gap no longer depends on the initial one. The second stage (\method{DRUNK-HUSKY})
starts from this point and runs an adaptive variant of the accelerated stochastic similar
triangles method \citep{gasnikov2018universal,gorbunov2020stochastic}, adjusting the stepsize to
the local curvature in the moderate-gradient regime. The analysis distinguishes steps in the
large-gradient regime, whose number is bounded by the total decrease of a potential, from
steps in the moderate-curvature regime, where the method attains an accelerated convergence rate.

\paragraph{Lower bound.}
The geometric terms for arbitrary randomized methods carry over from Part I of the
series \citep[Theorem~4.10]{rudomanov2026everest}. We prove the statistical term using
one-dimensional functions with a Lipschitz derivative, with Gaussian noise in
Section~\ref{sec:lower} and an erasure oracle in Section~\ref{sec:heavy}.

\paragraph{Related work.}
The convergence of clipping and normalization methods for stochastic
$(L_0,L_1)$-smooth problems has been studied by
\citet{zhang2020improved,gaash2025clippedsgd,chezhegov2025heavytailed}.
\citet{koloskova2023revisiting} analyze stochastic bias induced by gradient clipping
under classical smoothness.
\citet{gorbunov2020stochastic,sadiev2023high,nguyen2023improved} developed accelerated
methods for smooth objectives under heavy-tailed noise.
\citet{dvinskikh2026localize,elbakkali2026acceleration} proposed accelerated stochastic
methods for convex $(L_0,L_1)$-smooth functions. \citet{lobanov2026heavy} developed
an accelerated method under $(H_0,H_1)$-smoothness and heavy-tailed noise. Earlier parts
of the series studied the oracle complexity of deterministic convex optimization
\citep{rudomanov2026everest}, finite-sum minimization \citep{rudomanov2026everest2},
and monotone variational inequalities \citep{rudomanov2026everest3} under $(L_0,L_1)$-smoothness.
\citet{liang2026stationary} prove sharp oracle bounds for nonconvex optimization under
heavy-tailed noise and rule out dimension-independent bounds for nonconvex finite sums
under componentwise $(L_0,L_1)$-smoothness alone.
Appendix~\ref{app:literature} summarizes known bounds.

\paragraph{Generalized Lipschitz continuity and clipped AdamW.}
\citet{kovalev2026nonsmooth} and \citet{kovalev2026generalized} consider convex, possibly
nonsmooth functions whose subgradient norm is bounded by a function of the optimality gap,
$\norm{\nabla f(x)}\le M_0+M_1(f(x)-f^\ast)$, or more generally
$\norm{\nabla f(x)}^2\le\ell^2\bigl((f(x)-f^\ast)^2\bigr)$ for a concave function $\ell^2$
\citep[see also][]{grimmer2019convergence}. Convex $(L_0,L_1)$-smooth functions belong to
this class. Indeed, Lemma~\ref{lem:descent}, bound~\eqref{eq:grad-gap}, gives
\begin{equation}\label{eq:gen-lip}
 \norm{\nabla f(x)}^2\le 10\,L_0\bigl(f(x)-f^\ast\bigr)+25\,L_1^2\bigl(f(x)-f^\ast\bigr)^2.
\end{equation}
For the $(M_0,M_1)$ class, \citet{kovalev2026nonsmooth} proved iteration lower bounds
of $\exp(\Omega(RM_1))$ for SGD and AdaGrad-Norm and showed that clipped AdamW with a
scalar stepsize traverses the large-gradient regime in a number of iterations polynomial
in $RM_1$. For our class, the known guarantees for clipped AdamW in expectation are
(Appendix~\ref{app:adamw})
\[
 \widetilde O\Bigl((L_1R)^4+\frac{L_0R^2}\varepsilon+\frac{\sigma^2R^2}{\varepsilon^2}\Bigr)
\]
\citep[Corollary~5]{kovalev2026nonsmooth} and
\[
 O\Bigl(\Bigl[1+\frac{L_0R^2}\varepsilon+L_1^2R^2+\frac{\sigma^2R^2}{\varepsilon^2}\Bigr]
 \Bigl[1+L_1R+\log_+\frac{L_0R^2}\varepsilon\Bigr]\Bigr)
\]
\citep[Theorem~3]{kovalev2026generalized}.
Both bounds are worse than~\eqref{eq:intro-main}. They lack acceleration, with
$L_0R^2/\varepsilon$ in place of $\sqrt{L_0R^2/\varepsilon}$, and traversing the
large-gradient regime costs $(L_1R)^4$ or $(L_1R)^3$ calls in place of $L_1R$.
In the second bound, the logarithm of the initial optimality gap, which is of order $L_1R$
for the class specified only by the radius, also multiplies the statistical term.
The statistical term in the first bound agrees with ours up to a logarithmic factor,
with a guarantee in expectation. Whether a clipped AdamW-type method can attain
bound~\eqref{eq:intro-main} remains open.

\paragraph{Standard clipped SGD and last-iterate guarantees.}
For applications, guarantees for standard single-step clipped SGD without elaborate
auxiliary procedures are particularly important. These include last-iterate bounds for
heavy-tailed problems, established by \citet{chezhegov2026last}. For convex
$(L_0,L_1)$-smooth functions under noise with a finite $p$th moment ($p\in(1,2]$),
\citet{chezhegov2025heavytailed} were the first to prove high-probability bounds for
standard clipped SGD without exponential dependence on $L_1R$. Their complexity is of order
$\widetilde O\bigl(L_0R^2/\varepsilon+(L_1R)^2+(\sigma_pR/\varepsilon)^{p/(p-1)}\max\{L_1R,\log(1/\delta)\}\bigr)$.
Under its iteration conditions, the same work \citep[Theorem~3]{chezhegov2025heavytailed}
shows that clipped SGD with a fixed stepsize and clipping threshold requires this
multiplicative dependence on $L_1R$ up to logarithmic factors in the iteration budget. Our two-stage accelerated method decouples these terms,
making $L_1R$ additive and accelerating the smooth term to $\sqrt{L_0R^2/\varepsilon}$.

\paragraph{Organization.}
Section~\ref{sec:setting} defines the problem class and oracle model and states the main
result. Section~\ref{sec:upper} constructs the method that attains the upper bound, and
Section~\ref{sec:lower} proves the lower bounds. Section~\ref{sec:heavy} treats an oracle
with a finite moment and noise with a structured density. Section~\ref{sec:conclusion}
lists open questions. Proofs are given in Appendices~\ref{app:tools}--\ref{app:heavy},
and Appendix~\ref{app:literature} summarizes known bounds in a table.

\begin{table}[ht]
\centering\small
\caption{Results of this paper. Throughout, $0<\delta\le1/4$. The lower bounds hold for
$4\varepsilon\le L_0R^2$. The LB column indicates a matching lower bound.}
\label{tab:results}
\renewcommand\arraystretch{1.15}
\begin{tabularx}{\linewidth}{@{}P{.16\linewidth}P{.22\linewidth}cY@{}}
\toprule
Result & Noise & LB & Complexity $1+\mathcal T^\ast(\varepsilon,\delta)$\\
\midrule
Theorem~\ref{thm:main} & light tails~\eqref{eq:light} & \yes
 & $\Theta\Bigl(1+\sqrt{\dfrac{L_0R^2}\varepsilon}+L_1R+\dfrac{\sigma^2R^2}{\varepsilon^2}\log\dfrac e\delta\Bigr)$\\[4mm]
Theorem~\ref{thm:heavy-moderate} & $\E\norm{g-\nabla f}^p\le\sigma_p^p$,\newline condition~\eqref{eq:moderate} & \yes
 & $\Theta\Bigl(1+\sqrt{\dfrac{L_0R^2}\varepsilon}+L_1R\,+$\newline
 $+\,\Bigl(\dfrac{\sigma_pR}{\varepsilon}\Bigr)^{\frac p{p-1}}\log\dfrac e\delta\Bigr)$\\[4mm]
Theorem~\ref{thm:structured}(a) & symmetric density,\newline condition~\eqref{eq:moderate-Q} & \no
 & $O\Bigl(m\Bigl[1+\sqrt{\dfrac{L_0R^2}\varepsilon}+L_1R\,+$\newline
 $+\,\dfrac{m\bar\sigma^2R^2}{\varepsilon^2}\log\dfrac e\delta\Bigr]\Bigr)$\\[4mm]
Proposition\newline\ref{prop:erasure}(b) & $\E\norm{g-\nabla f}\le\sigma_1$ & \yes & for $\sigma_1R\ge4\varepsilon$, no finite number of calls suffices\\
\bottomrule
\end{tabularx}
\par\smallskip\raggedright\footnotesize
In the second row, the constants depend on $p$ and $a$ from condition~\eqref{eq:moderate}.
In the third row they depend on $a$, and $m>3/\min_j\beta_j$, with $\bar\sigma$ defined
in~\eqref{eq:median-var}. The bounds in the first two rows have no extra logarithmic factors.
\end{table}

\FloatBarrier
\section{Problem setting and main result}\label{sec:setting}

\subsection{Function class}

\begin{definition}[function class]\label{def:class}
For $L_0>0$ and $L_1\ge0$, let $\F_{L_0,L_1}^d$ denote the class of convex differentiable
functions $f:\R^d\to\R$ such that for every $x,y\in\R^d$,
\begin{equation}\label{eq:class}
 \norm{\nabla f(x)-\nabla f(y)}
 \le\Bigl(L_0+L_1\sup_{u\in[x,y]}\norm{\nabla f(u)}\Bigr)\norm{x-y} .
\end{equation}
Functions in this class are called \emph{$(L_0,L_1)$-smooth}.
\end{definition}

Inequality~\eqref{eq:class} is the symmetric $(L_0,L_1)$-smoothness condition
\citep[Assumption~1.3]{gorbunov2024methods}. It must hold throughout the space because
the method can query the gradient at any point. For $L_1=0$, this gives the class of
$L_0$-smooth convex functions, those with an $L_0$-Lipschitz gradient.
The class $\F_{L_0,L_1}^d$ is invariant under translations and orthogonal transformations
of the argument.

\begin{lemma}[characterization of the class, {\citealp[Lemma~2.2]{rudomanov2026everest}}]\label{lem:class}
Let $f:\R^d\to\R$ be convex and differentiable.
\begin{enumerate}
\item[(a)] $f\in\F_{L_0,L_1}^d$ if and only if for every $x,v\in\R^d$ the map
$t\mapsto\nabla f(x+tv)$ is locally absolutely continuous and satisfies, for almost every $t$,
\[
 \Bigl\|\frac{d}{dt}\nabla f(x+tv)\Bigr\|\le\bigl(L_0+L_1\norm{\nabla f(x+tv)}\bigr)\norm v .
\]
\item[(b)] If $f\in C^2(\R^d)$, then $f\in\F_{L_0,L_1}^d$ if and only if, for every $x$,
\[
 0\preceq\nabla^2f(x)\preceq\bigl(L_0+L_1\norm{\nabla f(x)}\bigr)I .
\]
\end{enumerate}
\end{lemma}

\begin{assumption}\label{asm:problem}
The function $f$ belongs to $\F_{L_0,L_1}^d$ and attains its minimum $f^\ast$
at a point $x^\ast$ such that $\norm{x^0-x^\ast}\le R$.
\end{assumption}

The method has no information about the initial optimality gap $f(x^0)-f^\ast$.

\subsection{Stochastic oracle}

Given a query $x\in\R^d$, the stochastic oracle $\mathcal O$ returns a vector
$\mathcal O(x,\xi)=g(x,\xi)$, where $\xi$ is a random element of a probability space
$(\Xi,P)$, and $g:\R^d\times\Xi\to\R^d$ is measurable. Each call uses a fresh
realization of $\xi$, independent of the previous ones.

\begin{assumption}[unbiasedness and light tails]\label{asm:light}
For every $x\in\R^d$, $\E g(x,\xi)=\nabla f(x)$. When $\sigma>0$,
\begin{equation}\label{eq:light}
 \E\exp\Bigl(\frac{\norm{g(x,\xi)-\nabla f(x)}^2}{\sigma^2}\Bigr)\le e ,
\end{equation}
and when $\sigma=0$, $g(x,\xi)=\nabla f(x)$ almost surely.
\end{assumption}

For $\sigma>0$, let $\tilde e=g(x,\xi)-\nabla f(x)$. By~\eqref{eq:light},
\begin{equation}\label{eq:light-tail}
\begin{aligned}
 \E\norm{\tilde e}^2/\sigma^2
 &\by{\le}{\text{Jensen}}\log\E\exp(\norm{\tilde e}^2/\sigma^2)\le1,\\
 \Prob\bigl\{\norm{\tilde e}>\eta\bigr\}
 &\by{\le}{\text{Markov}}\exp(-\eta^2/\sigma^2)\E\exp(\norm{\tilde e}^2/\sigma^2)
 \le\exp(1-\eta^2/\sigma^2)\quad(\eta\ge0).
\end{aligned}
\end{equation}

\paragraph{Algorithm model.}
The method knows $x^0$, $L_0$, $L_1$, $R$, $\sigma$, $\varepsilon$, and $\delta$, while
$f$, $f^\ast$, and $x^\ast$ are unknown. We allow internal randomization and specify
the method by measurable rules
\[
 x^k=M_k\bigl(\omega,\,g(x^1,\xi^1),\dots,g(x^{k-1},\xi^{k-1})\bigr),\qquad
 \hat x=\hat M\bigl(\omega,\,g(x^1,\xi^1),\dots,g(x^N,\xi^N)\bigr),
\]
where $\omega$ is an internal random element independent of the oracle samples.
The method can query any point and can return a point it has never queried. The oracle
provides no function values. Deterministic methods are the special case without $\omega$.

\begin{definition}[oracle complexity]\label{def:complexity}
A point $\hat x$ is an \emph{$(\varepsilon,\delta)$-solution} if
\[
 \Prob\bigl\{f(\hat x)-f^\ast\le\varepsilon\bigr\}\ge1-\delta .
\]
The \emph{oracle complexity} $\mathcal T^\ast(\varepsilon,\delta)$ is the smallest $N$
such that, for every dimension $d$, there exists a method that makes at most $N$ oracle
calls on each trajectory and returns an $(\varepsilon,\delta)$-solution for every function
satisfying Assumption~\ref{asm:problem} and every oracle satisfying Assumption~\ref{asm:light}.
\end{definition}

\subsection{Main result}

\begin{theorem}[oracle complexity under light-tailed noise]\label{thm:main}
For $0<\delta\le1/4$ and $4\varepsilon\le L_0R^2$,
\[
 1+\mathcal T^\ast(\varepsilon,\delta)
 =\Theta\Bigl(1+\sqrt{\frac{L_0R^2}{\varepsilon}}+L_1R
 +\frac{\sigma^2R^2}{\varepsilon^2}\log\frac e\delta\Bigr).
\]
\end{theorem}

Theorem~\ref{thm:upper} proves the upper bound, which holds for every $\varepsilon>0$.
Theorem~\ref{thm:lower} proves the lower bound.
\begin{itemize}
\item \emph{Terms.} The quantity $\sqrt{L_0R^2/\varepsilon}$ is the complexity of
$L_0$-smooth convex problems with exact gradients \citep{nemirovski1983problem,nesterov2018lectures},
$L_1R$ is the cost of traversing the large-gradient regime, and
$(\sigma R/\varepsilon)^2\log(e/\delta)$ is the statistical complexity of a one-dimensional
problem with $L_1=0$.
\item \emph{Special cases.} When $L_1=0$, we recover the bound for smooth functions.
When $\sigma=0$, we recover the tight complexity
$\Theta\bigl(1+\sqrt{L_0R^2/\varepsilon}+L_1R\bigr)$ without logarithmic factors for
randomized methods \citep[Theorem~4.10]{rudomanov2026everest}.
\item \emph{Lower bound.} It applies to arbitrary randomized methods with unrestricted
query-point norms and arbitrary output $\hat x$ (Definition~\ref{def:complexity},
Section~\ref{sec:lower}).
\end{itemize}

\section{Upper bound}\label{sec:upper}

We construct a method for a light-tailed stochastic oracle (Assumption~\ref{asm:light}).
Section~\ref{sec:heavy} extends it to an oracle with a finite moment of order $p\in(1,2]$.
The method has two stages, \method{RAPPEL} and \method{DRUNK-HUSKY}\footnote{The stage names refer to a mountain descent under noise. A \emph{rappel} is a descent down a rock face by rope, here in fixed steps. A \emph{drunk husky} evokes an accelerated stochastic descent with a team of huskies.},
and takes the number of second-stage iterations $K$ as input. In the first stage
(\method{RAPPEL}), constant-length steps along the normalized stochastic gradient move
the iterates out of the large-gradient regime to a point $w\in B(x^\ast,R)$ with controlled
gradient norm. The second stage (\method{DRUNK-HUSKY}) starts at $w$ and runs a variant
of the accelerated stochastic similar triangles method.

\subsection{First stage: the \texorpdfstring{\method{RAPPEL}}{RAPPEL} method}\label{sec:upper-first}

We assume below that $L_1R\ge1$. Otherwise, replace $L_1$ by $1/R$.
Let $\gamma\ge0$ be the method parameter that bounds the absolute stochastic gradient
error in Euclidean norm. We choose it below in~\eqref{eq:light-params} so that
$\norm{g(x,\xi)-\nabla f(x)}\le\gamma$ holds simultaneously at all oracle calls with
high probability. Define the stochastic gradient norm threshold
\begin{equation}\label{eq:threshold}
 H=\frac{L_0}{L_1}\exp\bigl(1+2\sqrt{L_1R}\bigr)+2\gamma\sqrt{L_1R} .
\end{equation}

\begin{algorithm}[ht]
\caption{\method{RAPPEL} (first stage)}\label{alg:first}
\begin{algorithmic}[1]
\Require $x^0$, $L_0$, $L_1$, $R$, $\gamma$
\State $x\gets x^0$
\For{$k=1,\ldots,\lfloor L_1R\rfloor+1$}
 \State $g\gets\mathcal O(x,\xi_k)$
 \If{$\norm{g}\le H$}
  \State \Return $(x,g)$
 \EndIf
 \State $x\gets x-\sqrt{R/L_1}\,g/\norm{g}$
\EndFor
\State \Return $(x,g)$
\end{algorithmic}
\end{algorithm}
\FloatBarrier

The inequality at a minimizer \citep[Lemma~3.2]{rudomanov2026everest}, derived
independently in Appendix~\ref{app:upper-first}, gives, for $\nabla f(x)\ne0$,
\begin{equation}\label{eq:depth}
 \Bigl\langle\frac{\nabla f(x)}{\norm{\nabla f(x)}},x-x^\ast\Bigr\rangle
 \ge\frac{\log\bigl(1+L_1\norm{\nabla f(x)}/L_0\bigr)-1}{L_1}.
\end{equation}

\begin{lemma}[first stage]\label{lem:first}
Algorithm~\ref{alg:first} makes at most $\lfloor L_1R\rfloor+1$ oracle calls.
If the absolute error of every stochastic gradient is at most $\gamma$, the algorithm
stops at the test $\norm{g}\le H$ and returns a point $w$ and its stochastic gradient $g$
such that $\norm{w-x^\ast}\le R$ and
\[
 f(w)-f^\ast\le R(\norm{g}+\gamma)\le R(H+\gamma).
\]
\end{lemma}

\begin{proof}
Let $h=\sqrt{R/L_1}$ and suppose $\norm{x-x^\ast}\le R$ and $\norm{g}>H$. Then
\[
 \norm{\nabla f(x)}\ge\norm{g}-\gamma
 >\frac{L_0}{L_1}\exp\bigl(1+2\sqrt{L_1R}\bigr),\qquad
 \left\langle\frac{\nabla f(x)}{\norm{\nabla f(x)}},x-x^\ast\right\rangle
 \by{>}{\eqref{eq:depth}}2h .
\]
Since $\norm{g/\norm{g}-\nabla f(x)/\norm{\nabla f(x)}}\le 2\gamma/\norm{g}$
and $\norm{g}>2\gamma\sqrt{L_1R}$, we have
\begin{align*}
 \Bigl\langle\frac{g}{\norm{g}},x-x^\ast\Bigr\rangle
 &>2h-\frac{2\gamma R}{\norm{g}}\ge h,\\
 \Bigl\|x-h\frac{g}{\norm{g}}-x^\ast\Bigr\|^2-\norm{x-x^\ast}^2
 &=h^2-2h\Bigl\langle\frac{g}{\norm{g}},x-x^\ast\Bigr\rangle<-h^2.
\end{align*}
There are strictly fewer than $R^2/h^2=L_1R$ such steps. Thus the test
$\norm{g}\le H$ stops the algorithm at $w\in B(x^\ast,R)$. Convexity gives
$f(w)-f^\ast\le R\norm{\nabla f(w)}\le R(\norm{g}+\gamma)\le R(H+\gamma)$.
\end{proof}

\subsection{Second stage: the \texorpdfstring{\method{DRUNK-HUSKY}}{DRUNK-HUSKY} method}\label{sec:upper-second}

Let $(w,g)$ be the output of the first stage and $\Delta=R(\norm{g}+\gamma)$ the
resulting upper bound on the initial optimality gap $f(w)-f^\ast$. If
$\Delta\le\varepsilon$, the method returns $w$ immediately. Otherwise, it runs the
second stage, an adaptive version of the classical accelerated stochastic similar
triangles method (SSTM, \citealp{gasnikov2018universal,gorbunov2020stochastic};
cf.\ AC-SA in~\citealp{lan2020first}).

The method maintains the current approximation $x$, an auxiliary point $v$, and a
cumulative weight $A>0$. Its analysis uses the standard potential function
\begin{equation}\label{eq:potential}
 \mathcal E(A,x,v)=A\bigl(f(x)-f^\ast\bigr)+\frac12\norm{v-x^\ast}^2 .
\end{equation}
With $A_0=R^2/(10\Delta)$, we have $\mathcal E(A_0,w,w)\le\frac35 R^2$. If the method
maintains $\mathcal E(A,x,v)\le\frac32 R^2$ throughout the run, stopping at
$A\ge 3R^2/(2\varepsilon)$ immediately guarantees $f(x)-f^\ast\le\varepsilon$ and
bounds the trajectory of the auxiliary point by $\norm{v-x^\ast}\le\sqrt3\,R$,
without any projections.

In classical SSTM for $L_0$-smooth problems \citep{gasnikov2018universal,gorbunov2020stochastic},
iteration $k$ with stochastic gradient $g_k$ at $y_k$ takes the form
\[
 y_k=(1-r_k)x_k+r_k v_k,\qquad
 A_{k+1}=A_k+\alpha_k,\qquad
 v_{k+1}=v_k-\alpha_k g_k,\qquad
 x_{k+1}=\frac{A_k x_k+\alpha_k v_{k+1}}{A_{k+1}}
\]
with $r_k$ of order $1/\sqrt{L_0A_k}$ and $\alpha_k=A_k r_k/(1-r_k)$, so that $A_k$
grows quadratically as $k^2/L_0$. Algorithm~\ref{alg:second} uses the same updates.
To account for $(L_0,L_1)$-smoothness and stochasticity, it maintains three invariants
when choosing $r_k$ and $\alpha_k$.
\begin{itemize}
\item \emph{The invariant $r_k\le r_{\max}$.} At the start, when $A_k$ is exponentially
small, the fixed cap $r_{\max}$ balances the number of steps in which $A_k$ grows
exponentially against the number of steps in the large-gradient regime. Once $A_k$ grows,
the standard accelerated regime takes over with $r_k=\bigl(12(L_0+2L_1\gamma)A_k\bigr)^{-1/2}$.
\item \emph{Local smoothness $\alpha_k r_k\le 2/(5L_k)$.} Since the curvature at $y_k$
is unknown in advance, the first response $g_{k,1}=\mathcal O(y_k,\xi_{k,1})$ gives the
local smoothness estimate $L_k=L_0+L_1(\norm{g_{k,1}}+\gamma)$. When $L_k$ is large,
the method reduces $\alpha_k$ so the effective gradient stepsize $\alpha_k r_k\le 2/(5L_k)$
stays in the regime of controlled gradient growth ($L_1\alpha_k r_k\norm{g_{k,2}}\le 4/5$).
\item \emph{Variance control $\alpha_k\le\alpha_{\max}$.} A standard stepsize cap for
accelerated stochastic methods \citep{lan2020first,gasnikov2018universal} limits the
accumulated variance over $K$ iterations. The updates of $v_{k+1}$ and $x_{k+1}$ use a
second independent response $g_{k,2}=\mathcal O(y_k,\xi_{k,2})$ (for $\sigma=0$,
$g_{k,2}=g_{k,1}$ suffices).
\end{itemize}

\begin{algorithm}[ht]
\caption{\method{DRUNK-HUSKY} (second stage, adaptive SSTM)}\label{alg:second}
\begin{algorithmic}[1]
\Require $w$, $L_0$, $L_1$, $R$, $\varepsilon$, $\Delta>\varepsilon$, $\gamma$, $\alpha_{\max}$, $K$
\State $x_0,v_0\gets w$,\quad $A_0\gets R^2/(10\Delta)$,\quad
$r_{\max}\gets\min\Bigl\{\dfrac12,\;\dfrac17\Bigl(\dfrac{\log(15\Delta/\varepsilon)}{(L_1R)^2}\Bigr)^{1/3}\Bigr\}$
\For{$k=0,\ldots,K-1$}
 \State $r_k\gets\min\Bigl\{r_{\max},\,\bigl(12(L_0+2L_1\gamma)A_k\bigr)^{-1/2}\Bigr\}$
 \State $y_k\gets(1-r_k)x_k+r_k v_k$
 \State $g_{k,1}\gets\mathcal O(y_k,\xi_{k,1})$
 \State $L_k\gets L_0+L_1(\norm{g_{k,1}}+\gamma)$
 \State $\alpha_k\gets\min\Bigl\{\alpha_{\max},\;\dfrac{A_k r_k}{1-r_k},\;\dfrac{2}{5L_k r_k}\Bigr\}$
 \State $g_{k,2}\gets\mathcal O(y_k,\xi_{k,2})$ \Comment{$\sigma=0$: $g_{k,2}\gets g_{k,1}$}
 \State $A_{k+1}\gets A_k+\alpha_k$
 \State $v_{k+1}\gets v_k-\alpha_k g_{k,2}$
 \State $x_{k+1}\gets\dfrac{A_k x_k+\alpha_k v_{k+1}}{A_{k+1}}$
 \If{$A_{k+1}\ge 3R^2/(2\varepsilon)$}
  \State \Return $x_{k+1}$
 \EndIf
\EndFor
\State \Return $x_K$
\end{algorithmic}
\end{algorithm}
\FloatBarrier

Both stages return their last iterate. The first returns $w$, and the second returns
$x_K$ (or $x_{k+1}$ when it stops by the potential criterion). Theorem~\ref{thm:upper}
guarantees accuracy at that point, without selecting the best iterate or performing
final averaging.

\proofdown{lem:second-energy}
\begin{lemma}[one iteration of the second stage]\label{lem:second-energy}
Let $\mathcal E(A,x,v)$ be the potential in~\eqref{eq:potential}. If iteration $k$ of
Algorithm~\ref{alg:second} satisfies $\norm{g_{k,1}-\nabla f(y_k)}\le\gamma$ and
$\norm{g_{k,2}-\nabla f(y_k)}\le\gamma$, then
\begin{equation}\label{eq:second-energy}
\begin{aligned}
 &\mathcal E(A_{k+1},x_{k+1},v_{k+1})-\mathcal E(A_k,x_k,v_k)\\
 &\qquad\le-\frac{\alpha_k^2}6\norm{\nabla f(y_k)}^2
    -\alpha_k\ip{g_{k,2}-\nabla f(y_k)}{v_k-x^\ast}
    +\frac{11}6\alpha_k^2\norm{g_{k,2}-\nabla f(y_k)}^2 .
\end{aligned}
\end{equation}
\end{lemma}

The condition $\alpha_k\le A_k r_k/(1-r_k)$ ensures that the update
$x_{k+1}=(A_k x_k+\alpha_k v_{k+1})/A_{k+1}$ is a convex combination of $x_k$ and the
gradient step $\tilde x_{k+1}=(1-r_k)x_k+r_k v_{k+1}=y_k-\alpha_k r_k g_{k,2}$,
with weight $\alpha_k/(A_{k+1}r_k)\in(0,1]$ on the latter. The negative term
$-\frac{\alpha_k^2}6\norm{\nabla f(y_k)}^2$ in~\eqref{eq:second-energy} bounds the
number of steps with large local curvature, at which $\alpha_k=2/(5L_k r_k)$ is active.
The growth of $A_k$ and the cap $\alpha_k\le\alpha_{\max}$ bound the number of remaining
steps (Lemma~\ref{lem:second-count} in Appendix~\ref{app:upper-energy}).

\subsection{Parameter choice and complexity bound}\label{sec:upper-parameters}

To achieve $(\varepsilon,\delta)$-accuracy, it suffices to take the number of second-stage iterations
\begin{equation}\label{eq:light-budget}
 K=\left\lceil C\left(1+\sqrt{\frac{L_0R^2}{\varepsilon}}+L_1R
   +\frac{\sigma^2R^2}{\varepsilon^2}\log\frac{16}{\delta}\right)\right\rceil
\end{equation}
with absolute constant $C=75$ (Appendix~\ref{app:upper-total}).
With this choice of $K\ge1$, set $\gamma$ and $\alpha_{\max}$ to
\begin{equation}\label{eq:light-params}
 \gamma=\sigma\sqrt{\log\frac{16}{\delta}+\log(3eK)},\qquad
 \alpha_{\max}=
 \begin{cases}
  \dfrac{R}{4\sigma\sqrt{K\log(16/\delta)}},&\sigma>0,\\[2ex]
  +\infty,&\sigma=0.
 \end{cases}
\end{equation}
The parameter $\alpha_{\max}$ depends only on the iteration budget $K$, the radius $R$,
and the noise scale $\sigma$, with no direct dependence on the target accuracy $\varepsilon$.
After the geometric phase, the cumulative weight grows as
$\Omega(K\alpha_{\max})=\Omega\bigl(R\sqrt{K}/(\sigma\sqrt{\log(16/\delta)})\bigr)$,
which gives an optimality gap of order $\sigma R\sqrt{\log(16/\delta)/K}$ for any finite $K$.
The choice $\sqrt{R/L_1}$ for the first-stage step length balances the costs of the two
stages in the large-gradient regime. The first stage takes at most $\lfloor L_1R\rfloor+1$
steps and reduces the contribution of the exponential term to $\log(15\Delta/\varepsilon)$
to order $\sqrt{L_1R}$. With the chosen $r_{\max}$, the second stage then spends
$O\bigl((L_1R\cdot\sqrt{L_1R})^{2/3}\bigr)=O(L_1R)$ iterations in the large-gradient regime.

\proofdown{thm:upper}
\begin{theorem}[upper bound]\label{thm:upper}
Let $\varepsilon>0$ and $0<\delta\le1/4$, and suppose Assumptions~\ref{asm:problem}
and~\ref{asm:light} hold. Then \method{RAPPEL} (Algorithm~\ref{alg:first}) and
\method{DRUNK-HUSKY} (Algorithm~\ref{alg:second}), with the iteration budget~\eqref{eq:light-budget}
and parameters~\eqref{eq:light-params}, return an $(\varepsilon,\delta)$-solution in
\[
 O\Bigl(1+\sqrt{\frac{L_0R^2}{\varepsilon}}+L_1R
 +\frac{\sigma^2R^2}{\varepsilon^2}\log\frac e\delta\Bigr)
\]
oracle calls on every trajectory.
\end{theorem}

\section{Lower bounds}\label{sec:lower}

The problem class is invariant under translations, so we set $x^0=0$ in this section.
The following theorem gives the main result of the section.

\begin{theorem}[lower bound]\label{thm:lower}
For $0<\delta\le1/4$ and $4\varepsilon\le L_0R^2$,
\[
 2\bigl(1+\mathcal T^\ast(\varepsilon,\delta)\bigr)\ge
 \underbrace{\frac1{75}\Bigl(1+\sqrt{\frac{L_0R^2}{\varepsilon}}+L_1R\Bigr)}_{\text{\citealp[Theorem~4.10]{rudomanov2026everest}}}
 +\underbrace{\frac{\sigma^2R^2}{29\,\varepsilon^2}\log\frac e\delta}_{\text{Theorem~\ref{thm:lower-stat}}} .
\]
\end{theorem}

Both terms on the right-hand side are lower bounds on $1+\mathcal T^\ast(\varepsilon,\delta)$,
so their maximum is at least half their sum.
\begin{itemize}
\item \emph{Geometric terms.} An exact oracle that reports both the function value and
its gradient satisfies Assumption~\ref{asm:light} with $\sigma=0$ and only gives the
method more information. Thus both terms, $\sqrt{L_0R^2/\varepsilon}$ and $L_1R$, carry over
without logarithmic factors from Theorem~4.10 of Part I \citep{rudomanov2026everest}.
That result uses a random orthogonal embedding of threshold chains conjugate to
strongly convex functions on a weighted simplex. The worst-case function is chosen
before the method makes its random decisions, so the argument also applies to randomized methods.
\item \emph{Statistical term} (Subsection~\ref{sec:lower-stat}). We use a pair of
one-dimensional Huber functions with minimizers at $\pm R$ and Gaussian noise.
For the finite $p$th moment case, we use an erasure oracle in Subsection~\ref{sec:heavy-lower}.
\end{itemize}

\subsection{Statistical term}\label{sec:lower-stat}

\begin{theorem}[statistical term]\label{thm:lower-stat}
If $\sigma>0$, $4\varepsilon\le L_0R^2$, and $0<\delta\le1/4$, then
\[
 \mathcal T^\ast(\varepsilon,\delta)\ge\frac{\sigma^2R^2}{29\,\varepsilon^2}\log\frac e\delta .
\]
\end{theorem}

\begin{proof}
The bound follows from the standard two-point testing argument
\citep[\S2.2]{tsybakov2009introduction}, applied to stochastic optimization via the
reduction to hypothesis testing \citep{agarwal2012information}.

\paragraph{Functions and oracle.}
Consider a pair of one-dimensional Huber functions with minimizers at $\pm R$ and Gaussian oracles
\begin{equation}\label{eq:two-points}
 f_\pm(x)=\begin{cases}
  \dfrac{2\varepsilon}{R^2}(x\mp R)^2, & |x\mp R|\le\dfrac{3R}{10},\\[8pt]
  \dfrac{6\varepsilon}{5R}\Bigl(|x\mp R|-\dfrac{3R}{20}\Bigr), & |x\mp R|>\dfrac{3R}{10},
 \end{cases}
 \qquad
 g_\pm(x,\xi)=f_\pm'(x)+c\sigma\,\xi,
\end{equation}
where $\xi\sim\mathcal N(0,1)$ and $c=\sqrt{(1-e^{-2})/2}$.
The functions $f_\pm$ are convex and continuously differentiable on $\R$, and their
second derivatives take the following values almost everywhere:
\[
 f_\pm''(x)\in\Bigl\{0,\;\frac{4\varepsilon}{R^2}\Bigr\}.
\]
Since $4\varepsilon/R^2\le L_0$, Lemma~\ref{lem:class}(a) implies that both functions
$f_\pm$ have an $L_0$-Lipschitz derivative and satisfy Assumption~\ref{asm:problem}.
Moreover, for every $x\in\R$,
\[
 |f_\pm'(x)|\le\frac{6\varepsilon}{5R}<\frac{2\varepsilon}{R},\qquad
 f_\pm(0)=\frac{6\varepsilon}{5R}\Bigl(R-\frac{3R}{20}\Bigr)=\frac{51}{50}\varepsilon>\varepsilon .
\]
In particular, the two sets of $\varepsilon$-solutions are disjoint:
\begin{equation}\label{eq:sign}
 f_+(x)\le\varepsilon\;\Rightarrow\; x>0,\qquad f_-(x)\le\varepsilon\;\Rightarrow\; x<0 .
\end{equation}
The oracles $g_\pm$ are unbiased and satisfy the light-tail condition~\eqref{eq:light}:
\begin{align*}
 \E\exp\biggl(\frac{(g_\pm(x,\xi)-f_\pm'(x))^2}{\sigma^2}\biggr)
 &=\E\exp\bigl(c^2\xi^2\bigr)\\
 &=\frac{1}{\sqrt{1-2c^2}}\\
 &=\frac{1}{\sqrt{e^{-2}}}\\
 &=e .
\end{align*}

\paragraph{Upper bound on the $\KL$ divergence.}
Suppose an arbitrary, possibly randomized, method makes $N$ oracle calls and returns an
$(\varepsilon,\delta)$-solution $\hat x$. Let $\Prob_+$ and $\Prob_-$ be the laws of the
query history and the output under $f_+$ and $f_-$, respectively. At each query $x^k$ the
conditional laws of the responses are $\mathcal N\bigl(f_+'(x^k),\,c^2\sigma^2\bigr)$ and
$\mathcal N\bigl(f_-'(x^k),\,c^2\sigma^2\bigr)$, so the chain rule for $\KL$ divergence gives
\begin{align*}
 \KL(\Prob_+\|\Prob_-)
 &=\sum_{k=1}^N\E_+\biggl[\frac{\bigl(f_+'(x^k)-f_-'(x^k)\bigr)^2}{2c^2\sigma^2}\biggr]\\
 &\le\sum_{k=1}^N\frac{\bigl(12\varepsilon/(5R)\bigr)^2}{2c^2\sigma^2}\\
 &=\frac{72\,N\varepsilon^2}{25c^2\sigma^2R^2} .
\end{align*}

\paragraph{Lower bound on the $\KL$ divergence.}
Consider the event $A=\{\hat x>0\}$. By~\eqref{eq:sign},
\[
 \Prob_+(A)\ge 1-\delta,\qquad
 \Prob_-(A)\le\delta .
\]
Applying the data processing inequality for $\KL$ divergence \citep[Chapter~2]{tsybakov2009introduction}
(cf.\ the Bretagnolle--Huber inequality~\citealp{bretagnolle1979}) and using the monotonicity
of binary divergence when $\Prob_+(A)\ge 1-\delta>\delta\ge\Prob_-(A)$, we obtain
\begin{align*}
 \KL(\Prob_+\|\Prob_-)
 &\ge \Prob_+(A)\log\frac{\Prob_+(A)}{\Prob_-(A)}
     +\bigl(1-\Prob_+(A)\bigr)\log\frac{1-\Prob_+(A)}{1-\Prob_-(A)}\\
 &\ge (1-\delta)\log\frac{1-\delta}{\delta}+\delta\log\frac{\delta}{1-\delta}\\
 &=(1-2\delta)\log\frac{1-\delta}{\delta}.
\end{align*}
Consider the function
\[
 \psi(\delta)=(1-2\delta)\cdot\frac{\log\bigl((1-\delta)/\delta\bigr)}{\log(e/\delta)},
 \qquad \delta\in(0,1/4].
\]
Both factors are positive and decreasing on $(0,1/4]$. For the second, this follows from the identity
\[
 \frac{\log\bigl((1-\delta)/\delta\bigr)}{\log(e/\delta)}
 =\frac{\log(e/\delta)-\log\bigl(e/(1-\delta)\bigr)}{\log(e/\delta)}
 =1-\frac{\log\bigl(e/(1-\delta)\bigr)}{\log(e/\delta)},
\]
in which the numerator increases and the denominator decreases as $\delta$ increases.
Thus, for all $\delta\in(0,1/4]$,
\[
 \psi(\delta)\ge\psi(1/4)=\frac{\log 3}{2\log(4e)},
\]
which gives the lower bound
\[
 \KL(\Prob_+\|\Prob_-)\ge\frac{\log 3}{2\log(4e)}\log\frac e\delta .
\]

\paragraph{Combining the two bounds.}
Comparing the upper and lower bounds on $\KL(\Prob_+\|\Prob_-)$ gives
\begin{align*}
 N
 &\ge\frac{25c^2\log 3}{144\log(4e)}\cdot\frac{\sigma^2R^2}{\varepsilon^2}\log\frac e\delta\\
 &=\frac{25(1-e^{-2})\log 3}{288\log(4e)}\cdot\frac{\sigma^2R^2}{\varepsilon^2}\log\frac e\delta\\
 &>\frac{\sigma^2R^2}{29\,\varepsilon^2}\log\frac e\delta ,
\end{align*}
where the last strict inequality follows from
\[
 \frac{25(1-e^{-2})\log 3}{288\log(4e)}>0{,}0345>\frac{1}{29}.\qedhere
\]
\end{proof}

\section{Oracles with a finite moment}\label{sec:heavy}

This section replaces the light-tail condition~\eqref{eq:light} with a weaker one.

\begin{assumption}[finite central moment]\label{asm:heavy}
For some $p\in(1,2]$ and $\sigma_p\ge0$, for every $x\in\R^d$,
\[
 \E g(x,\xi)=\nabla f(x),\qquad
 \E\norm{g(x,\xi)-\nabla f(x)}^p\le\sigma_p^p .
\]
\end{assumption}

For $p=2$, this is bounded variance. The method knows $p$ and $\sigma_p$.
Let $\mathcal T^\ast_p(\varepsilon,\delta)$ denote the oracle complexity in
Definition~\ref{def:complexity} with Assumption~\ref{asm:heavy} in place of
Assumption~\ref{asm:light}.

\subsection{Result}\label{sec:heavy-results}

We say that the failure probability is \emph{bounded below by an inverse polynomial
in the problem parameters} if, for some $a\ge1$,
\begin{equation}\label{eq:moderate}
 \log\frac e\delta\le a\log\Bigl(e+\sqrt{\frac{L_0R^2}{\varepsilon}}+L_1R
 +\Bigl(\frac{\sigma_pR}{\varepsilon}\Bigr)^{\frac p{p-1}}\Bigr).
\end{equation}
The right-hand side is at least $a$, so~\eqref{eq:moderate} holds for every
$\delta\ge e^{1-a}$, in particular for $\delta=1/4$ and $a=3$. The failure probability
is fixed before the method runs, and the condition can be checked from its known parameters.

\proofdown{thm:heavy-moderate}
\begin{theorem}[finite moment]\label{thm:heavy-moderate}
Let $1<p\le2$, $0<\delta\le1/4$, and $4\varepsilon\le L_0R^2$, and suppose
condition~\eqref{eq:moderate} holds. Then
\[
 1+\mathcal T^\ast_p(\varepsilon,\delta)
 =\Theta_{p,a}\Bigl(1+\sqrt{\frac{L_0R^2}{\varepsilon}}+L_1R
 +\Bigl(\frac{\sigma_pR}{\varepsilon}\Bigr)^{\frac p{p-1}}\log\frac e\delta\Bigr).
\]
\end{theorem}

The lower bound holds without condition~\eqref{eq:moderate}, and the upper bound
holds for every $\varepsilon>0$. Only the statistical term changes from
Theorem~\ref{thm:main}, with exponent $p/(p-1)\in[2,\infty)$ in place of $2$.

\subsection{Upper bound}\label{sec:heavy-upper}

We extend the two-stage scheme of Section~\ref{sec:upper} to an oracle with a finite $p$th
moment. Suppose the raw response $U$ at $x$ satisfies $\E\norm{U-\nabla f(x)}^p\le\sigma_p^p$
and $\norm{\E U-\nabla f(x)}\le\varrho$ (take $\varrho=0$ for the oracle in
Assumption~\ref{asm:heavy}). Assuming $L_1R\ge1$, we set the number of second-stage iterations to
\[
 K=O_{p,a}\Bigl(1+\sqrt{\frac{L_0R^2}{\varepsilon}}+L_1R
   +\Bigl(\frac{\sigma_pR}{\varepsilon}\Bigr)^{\frac p{p-1}}\log\frac{16}{\delta}\Bigr)
\]
with a sufficiently large constant $C_{p,a}$ (Appendix~\ref{app:upper-heavy}) and set
\begin{equation}\label{eq:clip-params}
 T=\frac{\varepsilon K}{64\,R\log(16/\delta)},\qquad
 \gamma=\frac T2,\qquad \tau=2T,\qquad \alpha_{\max}=\frac{3R^2}{\varepsilon K}.
\end{equation}
We change two elements of \method{RAPPEL} and \method{DRUNK-HUSKY}
(Algorithms~\ref{alg:first} and~\ref{alg:second}).
\begin{itemize}
\item \emph{Robust gradient estimate $\widetilde\nabla f(x)$.} To replace the single
response $g(x,\xi)$ (and the first response $g_{k,1}$ in the second stage), choose the
smallest integer $m_0\ge1$ such that
\[
 2K\bigl[4(6\sigma_p/T)^p\bigr]^{m_0}\le\frac\delta{16},
\]
and request $2m_0-1$ independent responses. For each response, find the smallest ball
centered at it that contains at least $m_0$ responses. Take $\widetilde\nabla f(x)$ to be
the center of the ball with the smallest radius, breaking ties by taking the first
\citep[cf.][Proposition~8]{hsu2016loss}.
For sufficiently large $C_{p,a}$, the base satisfies $4(6\sigma_p/T)^p\le 1/2$, and
condition~\eqref{eq:moderate} ensures $m_0=O_{p,a}(1)$ uniformly in the problem parameters
(Appendix~\ref{app:upper-heavy}).
\item \emph{Clipped step in the second stage (clipped-SSTM, \citealp{gorbunov2020stochastic}).}
For $g_{k,2}$, use a fresh independent response $U_k$ clipped around
$\widetilde\nabla f(y_k)$, namely $g_{k,2}=\Pi_{B(\widetilde\nabla f(y_k),T)}(U_k)$.
The update formulas in the second stage stay the same, with the following choices to
account for the unequal error bounds $\gamma=T/2$ and $\tau=2T$:
\begin{gather*}
 L_k=L_0+L_1\Bigl(\norm{\widetilde\nabla f(y_k)}+\frac{\gamma+\tau}{2}\Bigr),\\
 r_k=\min\Bigl\{r_{\max},\;\bigl(12(L_0+L_1(3\gamma+\tau)/2)A_k\bigr)^{-1/2}\Bigr\}.
\end{gather*}
\end{itemize}
The convergence proof is given in Appendix~\ref{app:upper-heavy}.

In practical implementations with finite variance ($p=2$), one can skip computing
the smallest-radius ball on $2m_0-1$ points and clip a single response. For symmetric
noise without finite variance, one can use the coordinatewise median from
Theorem~\ref{thm:structured}.

\subsection{Lower bounds}\label{sec:heavy-lower}

Take the functions $f_\pm$ in~\eqref{eq:two-points}, with minimizers at $\pm R$.
Their derivatives satisfy $|f_\pm'(x)|<2\varepsilon/R$ for all $x$.
An \emph{erasure oracle} with parameter $r\in[0,1)$ returns zero with probability $r$
and $f_\pm'(x)/(1-r)$ with probability $1-r$ at a query $x$. It is unbiased, and
\begin{equation}\label{eq:erasure}
 \E\bigl|g(x,\xi)-f_\pm'(x)\bigr|^p
 =|f_\pm'(x)|^p\Bigl[r+\frac{r^p}{(1-r)^{p-1}}\Bigr]
 \le\Bigl(\frac{2\varepsilon}R\Bigr)^p\Bigl[r+\frac{r^p}{(1-r)^{p-1}}\Bigr].
\end{equation}
With probability $r^N$ all $N$ responses are zero, in which case the method's output
has the same distribution under both signs.

\proofdown{prop:erasure}
\begin{proposition}[erasure oracle]\label{prop:erasure}
Let $4\varepsilon\le L_0R^2$.
\begin{enumerate}
\item[(a)] If $1<p\le2$ and $0<\delta\le1/4$, then
\[
 1+\mathcal T^\ast_p(\varepsilon,\delta)
 =\Omega_p\Bigl(\Bigl(\frac{\sigma_pR}{\varepsilon}\Bigr)^{\frac p{p-1}}\log\frac e\delta\Bigr).
\]
\item[(b)] If $p=1$ and $\sigma_1R\ge4\varepsilon$, no method with finitely many
calls returns an $(\varepsilon,\delta)$-solution for $\delta<1/2$.
\end{enumerate}
\end{proposition}

With the choice of $r$ in the proof, zero responses are rare when
$\sigma_pR/\varepsilon$ is small, and informative responses are rare when this ratio
is large. For $p=1$, the right-hand side of~\eqref{eq:erasure} equals
$2r|f_\pm'(x)|<4\varepsilon/R$ for every $r<1$, so $r$ can approach one.

\subsection{Noise with a structured density}\label{sec:heavy-structured}

\citet{puchkin2024breaking} showed that for noise with a specially structured density,
replacing a response by the median of several responses removes the need for moment
assumptions. The scheme of Subsection~\ref{sec:heavy-upper} extends to this class,
since it only requires a processed response with a finite second moment and small bias.

\proofdown{prop:biased}
\begin{proposition}[response with small bias]\label{prop:biased}
Suppose each call to the processed oracle uses $k$ fresh independent responses
from the original oracle and returns a vector $Q(x)$ at any point $x$ such that
\[
 \norm{\E Q(x)-\nabla f(x)}\le\varrho,\qquad \E\norm{Q(x)-\nabla f(x)}^2\le\sigma_Q^2 .
\]
Let $0<\delta\le1/4$, $a\ge1$, and suppose
\begin{equation}\label{eq:moderate-Q}
 \log\frac e\delta\le a\log\Bigl(e+\sqrt{\frac{L_0R^2}{\varepsilon}}+L_1R
 +\frac{\sigma_Q^2R^2}{\varepsilon^2}\Bigr).
\end{equation}
If $\varrho\le\varepsilon/(32R)$, Algorithms~\ref{alg:first} and~\ref{alg:second}
with processed responses return an $(\varepsilon,\delta)$-solution using
\[
 O_a\Bigl(k\Bigl[1+\sqrt{\frac{L_0R^2}{\varepsilon}}+L_1R
 +\frac{\sigma_Q^2R^2}{\varepsilon^2}\log\frac e\delta\Bigr]\Bigr)
\]
calls to the original oracle.
\end{proposition}

The scale $\varepsilon/R$ for the admissible bias already arises in one dimension.
For the functions in~\eqref{eq:two-points}, the same deterministic response
$Q(x)=(f_+'(x)+f_-'(x))/2$ has bias at most $2\varepsilon/R$ with respect to each
gradient. By~\eqref{eq:sign}, zero separates the two sets of $\varepsilon$-solutions.

\begin{assumption}[symmetric density, {\citealp[Proposition~4.1]{puchkin2024breaking}}]\label{asm:symmetric}
For every $x$ and $j=1,\dots,d$, the component $\nu_j$ of the noise
$\nu=g(x,\xi)-\nabla f(x)$ has a symmetric density $p_j$, and for some $B_j>0$ and $\beta_j>0$,
\[
 p_j(u)\le\frac{B_j}{\max\{1,|u|^{1+\beta_j}\}}\qquad\text{for all }u\in\R .
\]
Denote the noise scale by
\begin{equation}\label{eq:median-var}
 \bar\sigma^2=\sum_{j=1}^d\max\Bigl\{1,\Bigl(\frac{4B_j}{\beta_j}\Bigr)^{2/\beta_j}\Bigr\}.
\end{equation}
\end{assumption}

When $\beta_j\le1$, the condition allows noise with no expectation.
The Cauchy distribution, for example, satisfies it with $\beta_j=1$.
Let $m$ be an integer with $m>3/\min_j\beta_j$.
By \citet[Proposition~4.1 and bound~(18)]{puchkin2024breaking}, the coordinatewise median
${\rm Med}$ of $2m+1$ independent responses at $x$ is unbiased and satisfies
$\E\norm{{\rm Med}-\nabla f(x)}^2\le(2m+1)\bar\sigma^2$.

In the general case \citep[Assumption~2.1]{puchkin2024breaking}, the density of a noise
component is the sum of a symmetric heavy-tailed part and an antisymmetric part with a
finite second moment. The smoothed median of means ${\rm SMoM}_{m,n}(\theta)$ uses
$(2m+1)n$ responses, its bias decays as $1/n$, and the second moment of its error is
bounded \citep[Lemma~4.5]{puchkin2024breaking}.

\proofdown{thm:structured}
\begin{theorem}[noise with a structured density]\label{thm:structured}
Let $0<\delta\le1/4$ and $a\ge1$.
\begin{enumerate}
\item[(a)] Suppose Assumption~\ref{asm:symmetric} holds, $m>3/\min_j\beta_j$ is an
integer, and~\eqref{eq:moderate-Q} holds with $\sigma_Q^2=(2m+1)\bar\sigma^2$.
Then, for every $\varepsilon>0$, the method with the coordinatewise median returns an
$(\varepsilon,\delta)$-solution in
\[
 O_a\Bigl((2m+1)\Bigl[1+\sqrt{\frac{L_0R^2}{\varepsilon}}+L_1R
 +(2m+1)\frac{\bar\sigma^2R^2}{\varepsilon^2}\log\frac e\delta\Bigr]\Bigr)
\]
oracle calls.
\item[(b)] Suppose Assumption~2.1 of \citet{puchkin2024breaking} holds, $m,\theta$
meet the conditions of their Lemma~4.5, and $n$ is such that the bias of
${\rm SMoM}_{m,n}(\theta)$ is at most $\varepsilon/(32R)$, the second moment of its
error is at most $\sigma_Q^2$, and condition~\eqref{eq:moderate-Q} holds. Then the
method with the smoothed median of means returns an $(\varepsilon,\delta)$-solution in
\[
 O_a\Bigl((2m+1)\,n\,\Bigl[1+\sqrt{\frac{L_0R^2}{\varepsilon}}+L_1R
 +\frac{\sigma_Q^2R^2}{\varepsilon^2}\log\frac e\delta\Bigr]\Bigr)
\]
oracle calls.
\end{enumerate}
\end{theorem}

\begin{itemize}
\item \emph{Comparison with \citet{puchkin2024breaking}.} Their work considers smooth
functions and gives bounds for clipped-SGD and clipped-SSTM up to logarithmic factors.
Theorem~\ref{thm:structured} extends these results to the radius-bounded class of
$(L_0,L_1)$-smooth functions without extra logarithmic factors.
\item \emph{Dimension.} Assumption~\ref{asm:symmetric} is coordinatewise, so
$\bar\sigma^2$ typically grows linearly with $d$. The noise assumptions in
Theorems~\ref{thm:main} and~\ref{thm:heavy-moderate} are in terms of the norm,
and their bounds are dimension-free.
\item \emph{Asymmetric noise.} In part~(b), the factor $n$ of order $R/\varepsilon$
also multiplies the geometric terms, as in the bounds of \citet{puchkin2024breaking}.
\item \emph{Lower bounds.} A method receiving an exact gradient can itself add
independent noise of a known law. Thus $\sqrt{L_0R^2/\varepsilon}$ and $L_1R$ are
also necessary in the class of Assumption~\ref{asm:symmetric}
\citep[Theorem~4.10]{rudomanov2026everest}. Gaussian noise satisfies
Assumption~\ref{asm:symmetric} with $\beta_j=2$, so the statistical term is also
necessary (Theorem~\ref{thm:lower-stat}). We leave the precise dependence on
$B_j$ and $\beta_j$ open.
\end{itemize}

\section{Conclusion and open questions}\label{sec:conclusion}

For a convex $(L_0,L_1)$-smooth function with known radius $R$ and a stochastic gradient
with light tails, the oracle complexity of finding an $(\varepsilon,\delta)$-solution is
\[
 1+\sqrt{\frac{L_0R^2}{\varepsilon}}+L_1R+\frac{\sigma^2R^2}{\varepsilon^2}\log\frac e\delta .
\]
The upper and lower bounds match up to absolute constants, with no extra logarithmic
factors. Traversing the large-gradient regime, where the initial optimality gap can be
exponentially large in $L_1R$, costs $L_1R$ oracle calls, and this cost adds to the cost
of noise. A two-stage method attains the upper bound, and the lower bound holds for
randomized methods with arbitrary queries. For noise with a finite moment of order
$p\in(1,2]$ and failure probability bounded below by an inverse polynomial in the problem
parameters, the statistical term becomes $(\sigma_pR/\varepsilon)^{p/(p-1)}\log(e/\delta)$.
For noise with a symmetric density and no moments \citep{puchkin2024breaking}, the same
scheme works with the coordinatewise median of several responses.

\begin{enumerate}
\item \emph{Unknown parameters.} Can we achieve the same order if $L_0$, $L_1$, or
$\sigma$ is unknown? Both stages use these parameters, the first in the threshold~\eqref{eq:threshold}
and the second in the update coefficients and iteration count. Is there a fully adaptive
method that attains the optimal complexity without knowing these parameters?

\item \emph{Point-dependent noise.} In applications, the stochastic gradient variance often
grows with the gradient norm or the optimality gap. Assumption~2 of \citet{kovalev2026nonsmooth}
allows such noise. The stochastic gradient is the sum of a term with a bounded second moment
and a term whose norm is at most $G_1(f(x)-f^\ast)$. What is the cost of traversing the
large-gradient regime if the noise there is also exponentially large?
\end{enumerate}

% Place the references immediately after the main text, in smaller type.
\newpage
\begingroup
\renewcommand{\refname}{References}
\renewcommand{\bibfont}{\small}
\setlength{\bibsep}{1.5pt plus 0.5pt}
\bibliographystyle{plainnat}
\bibliography{references}
\endgroup
% Start the appendices on a new page and set them in smaller type.
\clearpage
\appendix
\begingroup
\small
\section{Auxiliary results}\label{app:tools}

\subsection{Inequalities for the function class}\label{app:tools-ineq}

\begin{lemma}[consequences of Grönwall's inequality, {\citealp[Lemma~A.1]{rudomanov2026everest}}]\label{lem:gronwall}
Let $f\in\F_{L_0,L_1}^d$. For all $x,y\in\R^d$,
\begin{align*}
 &(\text{a}) & L_0+L_1\norm{\nabla f(y)}
 &\le\bigl(L_0+L_1\norm{\nabla f(x)}\bigr)\exp\bigl(L_1\norm{y-x}\bigr),\\[4pt]
 &(\text{b}) & \norm{\nabla f(y)-\nabla f(x)}
 &\le\bigl(L_0+L_1\norm{\nabla f(x)}\bigr)\frac{\exp\bigl(L_1\norm{y-x}\bigr)-1}{L_1},
\end{align*}
where for $L_1=0$ the fraction is interpreted as $\norm{y-x}$.
\end{lemma}

\begin{lemma}[descent lemma, {\citealp[Lemma~3.1]{rudomanov2026everest}}]\label{lem:descent}
For any $y\in\R^d$, the point
\[
 y^+=y-\frac{\nabla f(y)}{4\bigl(L_0+L_1\norm{\nabla f(y)}\bigr)}
\]
satisfies
\[
 f(y^+)\le f(y)-\frac{5\norm{\nabla f(y)}^2}{24\bigl(L_0+L_1\norm{\nabla f(y)}\bigr)}.
\]
In particular, for $\Delta=f(y)-f^\ast$,
\begin{equation}\label{eq:grad-gap}
\begin{gathered}
 \norm{\nabla f(y)}^2\le 5\Delta\bigl(L_0+L_1\norm{\nabla f(y)}\bigr),\\[3pt]
 \norm{\nabla f(y)}\le 5\bigl(\sqrt{L_0\Delta}+L_1\Delta\bigr),\\[3pt]
 \norm{\nabla f(y)}^2\le 10L_0\Delta+25L_1^2\Delta^2 .
\end{gathered}
\end{equation}
\end{lemma}

We derive the last two bounds in~\eqref{eq:grad-gap} from the first. The quadratic inequality
\[
 \norm{\nabla f(y)}^2-5L_1\Delta\norm{\nabla f(y)}-5L_0\Delta\le 0
\]
gives the bound in terms of its larger root:
\begin{align*}
 \norm{\nabla f(y)}
 &\le\frac{5L_1\Delta+\sqrt{25L_1^2\Delta^2+20L_0\Delta}}{2}\\
 &\le\frac{5L_1\Delta+5L_1\Delta+2\sqrt{5L_0\Delta}}{2}\\
 &=5L_1\Delta+\sqrt{5L_0\Delta}\\
 &\le 5\bigl(\sqrt{L_0\Delta}+L_1\Delta\bigr).
\end{align*}
To bound the squared norm, apply Young's inequality to the product $5L_1\Delta\norm{\nabla f(y)}$:
\begin{align*}
 \norm{\nabla f(y)}^2
 &\le 5L_0\Delta+5L_1\Delta\norm{\nabla f(y)}\\
 &\le 5L_0\Delta+\frac{25L_1^2\Delta^2+\norm{\nabla f(y)}^2}{2}.
\end{align*}
Moving half of $\norm{\nabla f(y)}^2$ to the left-hand side and multiplying by $2$ gives
\[
 \norm{\nabla f(y)}^2\le 10L_0\Delta+25L_1^2\Delta^2 .
\]

The proof of the first stage uses the function
\begin{equation}\label{eq:phi}
 \Phi(G)=\frac{L_0}{L_1^2}\Bigl[\Bigl(1+\frac{L_1G}{L_0}\Bigr)
      \log\Bigl(1+\frac{L_1G}{L_0}\Bigr)-\frac{L_1G}{L_0}\Bigr],
 \qquad G\ge0,\quad L_1>0.
\end{equation}

\subsection{Probability inequalities}\label{app:exp-bound}

\begin{lemma}[sub-Gaussian moment generating function]\label{lem:sg-mgf}
If a random variable $Z$ satisfies $\E Z=0$ and $\E e^{Z^2}\le e$, then
\[
 \E e^{uZ}\le e^{u^2}\qquad\text{for all }u\in\R .
\]
\end{lemma}

\begin{proof}
We consider two cases according to the size of $|u|$.

\begin{itemize}
\item Case $|u|>1$.
Using $uZ\le(u^2+Z^2)/2$ and Jensen's inequality for the concave function
$t\mapsto\sqrt t$, we obtain
\begin{align*}
 \E e^{uZ}
 &\le e^{u^2/2}\,\E\bigl[e^{Z^2/2}\bigr]\\
 &\le e^{u^2/2}\bigl(\E e^{Z^2}\bigr)^{1/2}\\
 &\le e^{(u^2+1)/2}\\
 &\le e^{u^2},
\end{align*}
where the last inequality follows from $u^2>1$.

\item Case $|u|\le1$.
Expanding the exponential in a power series and using $|u|^m\le u^2$ for all $m\ge2$,
we have, for every $z\in\R$,
\begin{align*}
 e^{uz}-1-uz
 &=\sum_{m=2}^\infty\frac{(uz)^m}{m!}\\
 &\le u^2\sum_{m=2}^\infty\frac{|z|^m}{m!}\\
 &=u^2\bigl(e^{|z|}-1-|z|\bigr).
\end{align*}
To bound $e^s-1-s$ in terms of $e^{s^2}-1$ for $s\ge0$, bound each odd power by its
neighboring even powers:
\[
 s^3\le\frac14 s^2+s^4,\qquad
 s^{2j+1}\le\frac12\bigl(s^{2j}+s^{2j+2}\bigr)\qquad(j\ge2).
\]
Substituting these bounds into the series for $e^s-1-s$ gives
\begin{align*}
 e^s-1-s
 &=\frac{s^2}{2}+\frac{s^3}{6}+\frac{s^4}{24}+\sum_{j=2}^\infty\Bigl(\frac{s^{2j+1}}{(2j+1)!}+\frac{s^{2j+2}}{(2j+2)!}\Bigr)\\
 &\le\Bigl(\frac12+\frac1{24}\Bigr)s^2
    +\Bigl(\frac16+\frac1{24}+\frac1{240}\Bigr)s^4\\
 &\qquad+\sum_{j=3}^\infty\Bigl(\frac1{2(2j-1)!}+\frac1{(2j)!}+\frac1{2(2j+1)!}\Bigr)s^{2j}.
\end{align*}
We check the coefficients of the even powers $s^{2j}$:
\begin{gather*}
 \frac12+\frac1{24}=\frac{13}{24}=\frac{13}{24\cdot 1!},\qquad
 \frac16+\frac1{24}+\frac1{240}=\frac{17}{80}<\frac{13}{48}=\frac{13}{24\cdot 2!},\\
 \frac1{2(2j-1)!}+\frac1{(2j)!}+\frac1{2(2j+1)!}<\frac{13}{24\cdot j!}\qquad(j\ge3).
\end{gather*}
Therefore, for all $s\ge0$,
\[
 e^s-1-s\le\frac{13}{24}\sum_{j=1}^\infty\frac{s^{2j}}{j!}=\frac{13}{24}\bigl(e^{s^2}-1\bigr).
\]
Substituting $z=Z$, taking expectations, and using $\E Z=0$, $\E e^{Z^2}\le e$,
and $(13/24)(e-1)<1$ gives
\begin{align*}
 \E e^{uZ}
 &\le 1+\frac{13}{24}u^2\bigl(\E e^{Z^2}-1\bigr)\\
 &\le 1+\frac{13}{24}(e-1)u^2\\
 &<1+u^2\\
 &\le e^{u^2}.\qedhere
\end{align*}
\end{itemize}
\end{proof}

\begin{lemma}[maximal exponential inequality]\label{lem:exp-bound}
Let $(\F_i)_{i=0}^n$ be an increasing sequence of $\sigma$-algebras, with $X_i$
measurable with respect to $\F_i$ and $c_i\ge0$ measurable with respect to $\F_{i-1}$.
If $\E[\exp(X_i)\mid\F_{i-1}]\le\exp(c_i)$ and $\sum_{i=1}^n c_i\le C$ almost surely,
then for every $b>0$,
\[
 \Prob\Bigl\{\max_{1\le k\le n}\sum_{i=1}^k X_i>C+b\Bigr\}\le e^{-b}.
\]
\end{lemma}

\begin{proof}
Define the sequence of random variables by $M_0=1$ and
\[
 M_k=\exp\biggl(\sum_{i=1}^k(X_i-c_i)\biggr),\qquad k=1,\dots,n,
\]
and define the stopping time
\[
 \tau=\min\Bigl(\bigl\{k\in\{1,\dots,n\}:M_k>e^b\bigr\}\cup\{n\}\Bigr).
\]
For each $k=1,\dots,n$, the event $\{\tau\ge k\}$ and the random variables
$M_{k-1},c_k$ are $\F_{k-1}$-measurable. By the tower property of conditional expectation,
\begin{align*}
 \E\bigl[M_{\tau\wedge k}-M_{\tau\wedge(k-1)}\bigr]
 &=\E\bigl[\one\{\tau\ge k\}(M_k-M_{k-1})\bigr]\\
 &=\E\Bigl[\one\{\tau\ge k\}\,M_{k-1}\bigl(e^{-c_k}\E[\exp(X_k)\mid\F_{k-1}]-1\bigr)\Bigr]\\
 &\le 0.
\end{align*}
Summing these inequalities over $k=1,\dots,n$ gives
\[
 \E[M_\tau]\le\E[M_0]=1.
\]
Since $c_i\ge0$ and $\sum_{i=1}^n c_i\le C$ almost surely, we have
$\sum_{i=1}^k c_i\le C$ for each $k\in\{1,\dots,n\}$. Thus, if
$\max_{1\le k\le n}\sum_{i=1}^k X_i>C+b$, then
\[
 \max_{1\le k\le n}\sum_{i=1}^k(X_i-c_i)>b,
\]
so $\max_{1\le k\le n} M_k>e^b$ and, by the definition of the stopping time $\tau$,
$M_\tau>e^b$. Applying Markov's inequality to the nonnegative random variable $M_\tau$ gives
\begin{align*}
 \Prob\Bigl\{\max_{1\le k\le n}\sum_{i=1}^k X_i>C+b\Bigr\}
 &\le\Prob\bigl\{M_\tau>e^b\bigr\}\\
 &\le e^{-b}\E[M_\tau]\\
 &\le e^{-b}.\qedhere
\end{align*}
\end{proof}

\begin{lemma}[maximal Bernstein inequality]\label{lem:bernstein}
Let $Z_1,\dots,Z_n$ be random variables adapted to a filtration $(\F_i)_{i=0}^n$
of $\sigma$-algebras and suppose they satisfy almost surely
\[
 \E[Z_i\mid\F_{i-1}]=0,\qquad
 |Z_i|\le M,\qquad
 \sum_{i=1}^n \E[Z_i^2\mid\F_{i-1}]\le V_0
\]
for deterministic constants $M>0$ and $V_0\ge0$. Then for every $b>0$, with
probability at least $1-e^{-b}$,
\[
 \max_{1\le k\le n}\sum_{i=1}^k Z_i\le\sqrt{2V_0b}+\frac{Mb}{3}.
\]
\end{lemma}

\begin{proof}
If $V_0=0$, then $Z_i=0$ almost surely and the bound is immediate. Assume $V_0>0$.
Let $\lambda\in(0,3/M)$. Using $\E[Z_i\mid\F_{i-1}]=0$, $|Z_i|\le M$, and the
inequality $j!\ge 2\cdot 3^{j-2}$ for every $j\ge2$, we obtain
\begin{align*}
 \E\bigl[e^{\lambda Z_i}\mid\F_{i-1}\bigr]
 &=1+\sum_{j=2}^\infty\frac{\lambda^j\E[Z_i^j\mid\F_{i-1}]}{j!}\\
 &\le 1+\frac{\lambda^2\E[Z_i^2\mid\F_{i-1}]}{2}\sum_{j=2}^\infty\Bigl(\frac{\lambda M}{3}\Bigr)^{j-2}\\
 &=1+\frac{\lambda^2\E[Z_i^2\mid\F_{i-1}]}{2(1-\lambda M/3)}\\
 &\le\exp\biggl(\frac{\lambda^2\E[Z_i^2\mid\F_{i-1}]}{2(1-\lambda M/3)}\biggr).
\end{align*}
Apply Lemma~\ref{lem:exp-bound} to
\[
 X_i=\lambda Z_i,\qquad
 c_i=\frac{\lambda^2\E[Z_i^2\mid\F_{i-1}]}{2(1-\lambda M/3)}.
\]
By the condition on the sum of conditional variances, almost surely
\[
 \sum_{i=1}^n c_i\le\frac{\lambda^2 V_0}{2(1-\lambda M/3)}.
\]
Dividing by $\lambda>0$, we obtain, with probability at least $1-e^{-b}$,
\[
 \max_{1\le k\le n}\sum_{i=1}^k Z_i\le\frac{\lambda V_0}{2(1-\lambda M/3)}+\frac{b}{\lambda}.
\]
Choose
\[
 \lambda=\biggl(\sqrt{\frac{V_0}{2b}}+\frac{M}{3}\biggr)^{-1}\in\Bigl(0,\frac3M\Bigr).
\]
For this choice,
\[
 1-\frac{\lambda M}{3}=\lambda\sqrt{\frac{V_0}{2b}}.
\]
Substituting into the bound gives the desired inequality:
\begin{align*}
 \frac{\lambda V_0}{2(1-\lambda M/3)}+\frac{b}{\lambda}
 &=\frac{\lambda V_0}{2\lambda\sqrt{V_0/(2b)}}+b\biggl(\sqrt{\frac{V_0}{2b}}+\frac{M}{3}\biggr)\\
 &=\sqrt{\frac{V_0b}{2}}+\sqrt{\frac{V_0b}{2}}+\frac{Mb}{3}\\
 &=\sqrt{2V_0b}+\frac{Mb}{3}.\qedhere
\end{align*}
\end{proof}

\Needspace{12\baselineskip}
\section{Proofs of the upper bound}\label{app:upper}

\subsection{Inequality at the minimizer}\label{app:upper-first}

We prove~\eqref{eq:depth} for any $x\in\R^d$ with $\nabla f(x)\ne0$.
Write the unit gradient direction as
\[
 e=\frac{\nabla f(x)}{\norm{\nabla f(x)}}.
\]
For any $q\ge0$, consider the point $x^\ast+qe$. The fundamental theorem of calculus,
Cauchy--Schwarz, Lemma~\ref{lem:gronwall}(b), and $\nabla f(x^\ast)=0$ give
\begin{align*}
 f(x^\ast+qe)-f^\ast
 &=\int_0^q\ip{\nabla f(x^\ast+se)}{e}\,ds\\
 &\le\int_0^q\norm{\nabla f(x^\ast+se)-\nabla f(x^\ast)}\,ds\\
 &\le\int_0^q\frac{L_0}{L_1}\bigl(e^{L_1s}-1\bigr)\,ds\\
 &=\frac{L_0}{L_1^2}\bigl(e^{L_1q}-1-L_1q\bigr).
\end{align*}
Convexity of $f$ at $x$ also gives
\begin{align*}
 f(x^\ast+qe)-f^\ast
 &\ge\bigl(f(x)-f^\ast\bigr)+\ip{\nabla f(x)}{x^\ast+qe-x}\\
 &\ge\ip{\nabla f(x)}{x^\ast-x}+q\norm{\nabla f(x)}.
\end{align*}
Comparing the upper and lower bounds on $f(x^\ast+qe)-f^\ast$ gives, for every $q\ge0$,
\[
 \ip{\nabla f(x)}{x-x^\ast}
 \ge q\norm{\nabla f(x)}-\frac{L_0}{L_1^2}\bigl(e^{L_1q}-1-L_1q\bigr).
\]
The right-hand side is maximized over $q\ge0$ at
\[
 q=\frac{1}{L_1}\log\Bigl(1+\frac{L_1\norm{\nabla f(x)}}{L_0}\Bigr)
\]
and its maximum equals $\Phi(\norm{\nabla f(x)})$ from~\eqref{eq:phi}.
Setting $t=L_1\norm{\nabla f(x)}/L_0>0$ and dividing by $\norm{\nabla f(x)}$ gives~\eqref{eq:depth}:
\begin{align*}
 \Bigl\langle\frac{\nabla f(x)}{\norm{\nabla f(x)}},x-x^\ast\Bigr\rangle
 &\ge\frac{\Phi(\norm{\nabla f(x)})}{\norm{\nabla f(x)}}\\
 &=\frac{1}{L_1}\Bigl[\Bigl(1+\frac1t\Bigr)\log(1+t)-1\Bigr]\\
 &\ge\frac{\log(1+t)-1}{L_1}\\
 &=\frac{\log\bigl(1+L_1\norm{\nabla f(x)}/L_0\bigr)-1}{L_1}.
\end{align*}

\subsection{Potential and iteration count for the second stage}\label{app:upper-energy}

\begin{proof}[Proof of Lemma~\ref{lem:second-energy}\proofup{lem:second-energy}]
Let $\tilde e_k=g_{k,2}-\nabla f(y_k)$. The lemma assumes
$\norm{g_{k,1}-\nabla f(y_k)}\le\gamma$ and $\norm{\tilde e_k}\le\gamma$.
By the triangle inequality and the definition $L_k=L_0+L_1(\norm{g_{k,1}}+\gamma)$,
\begin{align*}
 L_0+L_1\norm{\nabla f(y_k)}
 &\le L_0+L_1\bigl(\norm{g_{k,1}}+\norm{\nabla f(y_k)-g_{k,1}}\bigr)\\
 &\le L_0+L_1(\norm{g_{k,1}}+\gamma)\\
 &=L_k
\end{align*}
and similarly for the second stochastic gradient,
\begin{align*}
 L_1\norm{g_{k,2}}
 &\le L_1\bigl(\norm{g_{k,1}}+\norm{g_{k,1}-\nabla f(y_k)}+\norm{\tilde e_k}\bigr)\\
 &\le L_1(\norm{g_{k,1}}+2\gamma)\\
 &\le 2L_k .
\end{align*}

\paragraph{Step 1. Convex representation of $x_{k+1}$}
Introduce the auxiliary point and weight
\[
 \tilde x_{k+1}=(1-r_k)x_k+r_k v_{k+1}=y_k-\alpha_k r_k g_{k,2},\qquad
 \theta_k=\frac{\alpha_k}{A_{k+1}r_k}.
\]
Since $\alpha_k\le A_k r_k/(1-r_k)$, we have $\alpha_k(1-r_k)\le A_k r_k$, that is,
$\alpha_k\le (A_k+\alpha_k)r_k=A_{k+1}r_k$, so $\theta_k\in(0,1]$. We also have
\begin{align*}
 (1-\theta_k)x_k+\theta_k\tilde x_{k+1}
 &=(1-\theta_k)x_k+\theta_k\bigl((1-r_k)x_k+r_k v_{k+1}\bigr)\\
 &=(1-\theta_k r_k)x_k+\theta_k r_k v_{k+1}\\
 &=\Bigl(1-\frac{\alpha_k}{A_{k+1}}\Bigr)x_k+\frac{\alpha_k}{A_{k+1}}v_{k+1}\\
 &=\frac{A_k x_k+\alpha_k v_{k+1}}{A_{k+1}}\\
 &=x_{k+1}.
\end{align*}

\paragraph{Step 2. Local quadratic bound along $[y_k,\tilde x_{k+1}]$}
By the definition of $\alpha_k$, we have $\alpha_k\le 2/(5L_k r_k)$, so
\[
 \alpha_k r_k\le\frac{2}{5L_k},\qquad
 L_1\alpha_k r_k\norm{g_{k,2}}
 \le\frac{2L_1\norm{g_{k,2}}}{5L_k}
 \le\frac{4}{5}.
\]
The function $u\mapsto(e^u-1-u)/u^2$ increases for $u>0$, so for all $u\in(0,4/5]$,
\[
 \frac{e^u-1-u}{u^2}
 \le\frac{e^{4/5}-1-4/5}{(4/5)^2}
 =\frac{25}{16}\Bigl(e^{4/5}-\frac95\Bigr)
 <\frac23 .
\]
Integrating along $[y_k,\tilde x_{k+1}]$, where $\tilde x_{k+1}-y_k=-\alpha_k r_k g_{k,2}$,
and applying Lemma~\ref{lem:gronwall}(b) with $L_0+L_1\norm{\nabla f(y_k)}\le L_k$ gives
\begin{align*}
 f(\tilde x_{k+1})-f(y_k)
 &=-\alpha_k r_k\ip{\nabla f(y_k)}{g_{k,2}}
   +\int_0^{\alpha_k r_k}\ip{\nabla f(y_k-sg_{k,2})-\nabla f(y_k)}{-g_{k,2}}\,ds\\
 &\le -\alpha_k r_k\ip{\nabla f(y_k)}{g_{k,2}}
   +\bigl(L_0+L_1\norm{\nabla f(y_k)}\bigr)\norm{g_{k,2}}
    \int_0^{\alpha_k r_k}\frac{e^{L_1s\norm{g_{k,2}}}-1}{L_1}\,ds\\
 &\le -\alpha_k r_k\ip{\nabla f(y_k)}{g_{k,2}}
   +L_k\frac{e^{L_1\alpha_k r_k\norm{g_{k,2}}}-1-L_1\alpha_k r_k\norm{g_{k,2}}}{L_1^2}\\
 &\le -\alpha_k r_k\ip{\nabla f(y_k)}{g_{k,2}}
   +\frac23 L_k(\alpha_k r_k)^2\norm{g_{k,2}}^2\\
 &\le -\alpha_k r_k\ip{\nabla f(y_k)}{g_{k,2}}
   +\frac4{15}\alpha_k r_k\norm{g_{k,2}}^2 ,
\end{align*}
where the last step uses $L_k\alpha_k r_k\le 2/5$.

\paragraph{Step 3. Change in the objective term of the potential}
By convexity of $f$ and the identity $x_{k+1}=(1-\theta_k)x_k+\theta_k\tilde x_{k+1}$, we have
\begin{align*}
 A_{k+1}\bigl(f(x_{k+1})-f^\ast\bigr)-A_k\bigl(f(x_k)-f^\ast\bigr)
 &\le A_{k+1}\Bigl[(1-\theta_k)\bigl(f(x_k)-f^\ast\bigr)+\theta_k\bigl(f(\tilde x_{k+1})-f^\ast\bigr)\Bigr]\\
 &\qquad -A_k\bigl(f(x_k)-f^\ast\bigr)\\
 &=\frac{\alpha_k}{r_k}\Bigl[f(\tilde x_{k+1})-(1-r_k)f(x_k)-r_k f^\ast\Bigr],
\end{align*}
since $A_{k+1}\theta_k=\alpha_k/r_k$ and $A_{k+1}(1-\theta_k)-A_k=\alpha_k-\alpha_k/r_k=-\alpha_k(1-r_k)/r_k$.
Apply the convexity inequality at $y_k$ to $f(x_k)$ and $f^\ast$:
\begin{align*}
 (1-r_k)f(x_k)+r_k f^\ast
 &\ge f(y_k)+\ip{\nabla f(y_k)}{(1-r_k)(x_k-y_k)+r_k(x^\ast-y_k)}\\
 &=f(y_k)-r_k\ip{\nabla f(y_k)}{v_k-x^\ast},
\end{align*}
where we used $(1-r_k)(y_k-x_k)+r_k(y_k-x^\ast)=r_k(v_k-x^\ast)$, which follows from
$y_k=(1-r_k)x_k+r_k v_k$. Substituting this bound and the result of Step~2 gives
\begin{align*}
 A_{k+1}\bigl(f(x_{k+1})-f^\ast\bigr)-A_k\bigl(f(x_k)-f^\ast\bigr)
 &\le\frac{\alpha_k}{r_k}\bigl(f(\tilde x_{k+1})-f(y_k)\bigr)
    +\alpha_k\ip{\nabla f(y_k)}{v_k-x^\ast}\\
 &\le\alpha_k\ip{\nabla f(y_k)}{v_k-x^\ast}
    -\alpha_k^2\ip{\nabla f(y_k)}{g_{k,2}}
    +\frac4{15}\alpha_k^2\norm{g_{k,2}}^2 .
\end{align*}

\paragraph{Step 4. Change in the quadratic term and combination}
The update $v_{k+1}=v_k-\alpha_k g_{k,2}$ gives the identity
\[
 \frac12\bigl(\norm{v_{k+1}-x^\ast}^2-\norm{v_k-x^\ast}^2\bigr)
 =-\alpha_k\ip{g_{k,2}}{v_k-x^\ast}+\frac{\alpha_k^2}{2}\norm{g_{k,2}}^2 .
\]
Adding the bound from Step~3 and using $\nabla f(y_k)-g_{k,2}=-\tilde e_k$ gives
\begin{align*}
 \mathcal E(A_{k+1},x_{k+1},v_{k+1})-\mathcal E(A_k,x_k,v_k)
 &\le -\alpha_k\ip{\tilde e_k}{v_k-x^\ast}
     -\alpha_k^2\ip{\nabla f(y_k)}{g_{k,2}}
     +\frac{23}{30}\alpha_k^2\norm{g_{k,2}}^2\\
 &= -\alpha_k\ip{\tilde e_k}{v_k-x^\ast}
    -\frac7{30}\alpha_k^2\norm{g_{k,2}}^2
    +\alpha_k^2\ip{\tilde e_k}{g_{k,2}}.
\end{align*}
Substitute $g_{k,2}=\nabla f(y_k)+\tilde e_k$:
\begin{align*}
 -\frac7{30}\norm{g_{k,2}}^2+\ip{\tilde e_k}{g_{k,2}}
 &=-\frac7{30}\norm{\nabla f(y_k)}^2
   -\frac{14}{30}\ip{\tilde e_k}{\nabla f(y_k)}
   -\frac7{30}\norm{\tilde e_k}^2
   +\ip{\tilde e_k}{\nabla f(y_k)}
   +\norm{\tilde e_k}^2\\
 &=-\frac7{30}\norm{\nabla f(y_k)}^2
   +\frac8{15}\ip{\tilde e_k}{\nabla f(y_k)}
   +\frac{23}{30}\norm{\tilde e_k}^2.
\end{align*}
By Young's inequality,
\[
 \frac8{15}\ip{\tilde e_k}{\nabla f(y_k)}
 \le\frac1{15}\norm{\nabla f(y_k)}^2+\frac{16}{15}\norm{\tilde e_k}^2.
\]
Combining the two identities and observing that
\[
 -\frac{7}{30}+\frac{1}{15}=-\frac{1}{6},\qquad
 \frac{23}{30}+\frac{16}{15}=\frac{55}{30}=\frac{11}{6},
\]
we obtain
\[
 \mathcal E(A_{k+1},x_{k+1},v_{k+1})-\mathcal E(A_k,x_k,v_k)
 \le -\alpha_k\ip{\tilde e_k}{v_k-x^\ast}
     -\frac{\alpha_k^2}{6}\norm{\nabla f(y_k)}^2
     +\frac{11}{6}\alpha_k^2\norm{\tilde e_k}^2 .\qedhere
\]
\end{proof}

\paragraph{Unequal error bounds}
The same proof applies in Subsection~\ref{sec:heavy-upper} to the unequal bounds
$\norm{\widetilde\nabla f(y_k)-\nabla f(y_k)}\le\gamma$ and $\norm{\tilde e_k}\le\tau$
with $\tau\ge\gamma$, if we define the local smoothness estimate as
\[
 L_k=L_0+L_1\Bigl(\norm{\widetilde\nabla f(y_k)}+\frac{\gamma+\tau}{2}\Bigr).
\]
Indeed, since $(\gamma+\tau)/2\ge\gamma$, both of the required inequalities hold again:
\begin{gather*}
 L_0+L_1\norm{\nabla f(y_k)}
 \le L_0+L_1\bigl(\norm{\widetilde\nabla f(y_k)}+\gamma\bigr)
 \le L_k,\\
 L_1\norm{g_{k,2}}
 \le L_1\bigl(\norm{\widetilde\nabla f(y_k)}+\gamma+\tau\bigr)
 \le 2L_k .
\end{gather*}

\begin{lemma}[iteration count]\label{lem:second-count}
Suppose $\norm{w-x^\ast}\le R$ and $f(w)-f^\ast\le\Delta$ with $\Delta>\varepsilon$.
Assume that the conditions of Lemma~\ref{lem:second-energy} hold on every iteration
$k$ performed by Algorithm~\ref{alg:second}, and that $\tilde e_k=g_{k,2}-\nabla f(y_k)$ satisfies
\begin{equation}\label{eq:errors-budget}
 \sum_{k}\Bigl(-\alpha_k\ip{\tilde e_k}{v_k-x^\ast}+\frac{11}{6}\alpha_k^2\norm{\tilde e_k}^2\Bigr)\le\frac{9}{10} R^2 .
\end{equation}
If
\begin{equation}\label{eq:count-cond}
 K\ge\frac{3R^2}{2\varepsilon\,\alpha_{\max}}
    +\max\biggl\{3\log\frac{15\Delta}{\varepsilon},\;11\Bigl(L_1R\log\frac{15\Delta}{\varepsilon}\Bigr)^{2/3}\biggr\}
    +9\sqrt{\frac{(L_0+2L_1\gamma)R^2}{\varepsilon}} ,
\end{equation}
then Algorithm~\ref{alg:second} reaches $A_{k+1}\ge 3R^2/(2\varepsilon)$ and returns a point
with optimality gap at most $\varepsilon$. (For unequal error bounds $\gamma\le\tau$,
replace $L_0+2L_1\gamma$ by $L_0+L_1(3\gamma+\tau)/2$ in the last term.)
\end{lemma}

\begin{proof}
With initial weight $A_0=R^2/(10\Delta)$ and initial points $x_0=v_0=w$,
\begin{align*}
 \mathcal E(A_0,x_0,v_0)
 &=A_0\bigl(f(w)-f^\ast\bigr)+\frac12\norm{w-x^\ast}^2\\
 &\le\frac{R^2}{10\Delta}\cdot\Delta+\frac12 R^2\\
 &=\frac35 R^2.
\end{align*}
Summing~\eqref{eq:second-energy} over the iterations $k=0,\dots,m-1$ and
substituting~\eqref{eq:errors-budget} gives
\begin{equation}\label{eq:sum-energy}
 \mathcal E(A_m,x_m,v_m)+\frac16\sum_{k=0}^{m-1} \alpha_k^2\norm{\nabla f(y_k)}^2
 \le\mathcal E(A_0,x_0,v_0)+\frac{9}{10}R^2
 \le\frac32 R^2 .
\end{equation}
If some iteration reaches $A_m\ge 3R^2/(2\varepsilon)$, then~\eqref{eq:sum-energy} immediately gives
\[
 f(x_m)-f^\ast\le\frac{\mathcal E(A_m,x_m,v_m)}{A_m}\le\frac{3R^2/2}{3R^2/(2\varepsilon)}=\varepsilon .
\]

Suppose for contradiction that $A_K<3R^2/(2\varepsilon)$ after all $K$ iterations.
Partition the iteration indices $\{0,\dots,K-1\}$ into four sets by the active argument
in the definition of $\alpha_k$ on line~7 of Algorithm~\ref{alg:second} and bound each set's cardinality.

\begin{itemize}
\item Case 1: $\alpha_k=\alpha_{\max}$.
Since $\alpha_k>0$ at every step and
\[
 \sum_{k=0}^{K-1}\alpha_k=A_K-A_0<\frac{3R^2}{2\varepsilon},
\]
the number of iterations with $\alpha_k=\alpha_{\max}$ is strictly less than
\[
 \frac{3R^2}{2\varepsilon\,\alpha_{\max}}.
\]

\item Case 2: $\alpha_k=A_k r_k/(1-r_k)$ with $r_k=r_{\max}$.
Each such step has $A_{k+1}=A_k+\alpha_k=A_k/(1-r_{\max})$, so the logarithm of $A_k$ increases by
\[
 \log A_{k+1}-\log A_k
 =\log\frac{1}{1-r_{\max}}
 =-\log(1-r_{\max})
 \ge r_{\max}.
\]
The total increase in $\log A_k$ over all iterations is strictly less than
\[
 \log\frac{A_K}{A_0}
 <\log\frac{3R^2/(2\varepsilon)}{R^2/(10\Delta)}
 =\log\frac{15\Delta}{\varepsilon}.
\]
Thus the number of iterations in Case~2 is strictly less than
\[
 \frac{1}{r_{\max}}\log\frac{15\Delta}{\varepsilon}.
\]

\item Case 3: $\alpha_k=A_k r_k/(1-r_k)$ with $r_k=\bigl(12(L_0+2L_1\gamma)A_k\bigr)^{-1/2}$.
Again $A_{k+1}=A_k/(1-r_k)$. Using $(1-r)^{-1/2}-1\ge r/2$ for $r\in(0,1)$ gives
\begin{align*}
 \sqrt{A_{k+1}}-\sqrt{A_k}
 &=\sqrt{A_k}\Bigl(\frac1{\sqrt{1-r_k}}-1\Bigr)\\
 &\ge\frac12\sqrt{A_k}\,r_k\\
 &=\frac{1}{2\sqrt{12(L_0+2L_1\gamma)}}\\
 &=\frac{1}{4\sqrt{3(L_0+2L_1\gamma)}} .
\end{align*}
Since $\sqrt{A_K}<\sqrt{3/(2\varepsilon)}\,R$, the number of such iterations is strictly less than
\[
 4\sqrt{3(L_0+2L_1\gamma)}\cdot\sqrt{\frac{3R^2}{2\varepsilon}}
 =6\sqrt2\,\sqrt{\frac{(L_0+2L_1\gamma)R^2}{\varepsilon}}
 <9\sqrt{\frac{(L_0+2L_1\gamma)R^2}{\varepsilon}} .
\]

\item Case 4: $\alpha_k=2/(5L_k r_k)<A_k r_k/(1-r_k)$.
The algorithm ensures $r_k\le 1/2$ and $12(L_0+2L_1\gamma)A_k r_k^2\le 1$, so
\begin{align*}
 \frac{2}{5L_k r_k}
 &<\frac{A_k r_k}{1-r_k}\\
 &\le 2A_k r_k\\
 &\le\frac{1}{6(L_0+2L_1\gamma)r_k}.
\end{align*}
Multiplying the outer terms by $r_k$ and solving for $L_k$ gives
\[
 L_k>\frac{12}{5}(L_0+2L_1\gamma).
\]
Also, $\norm{g_{k,1}-\nabla f(y_k)}\le\gamma$ gives
\begin{align*}
 L_k
 &=L_0+L_1(\norm{g_{k,1}}+\gamma)\\
 &\le (L_0+2L_1\gamma)+L_1\norm{\nabla f(y_k)}\\
 &<\frac{5}{12}L_k+L_1\norm{\nabla f(y_k)}.
\end{align*}
Moving $(5/12)L_k$ to the left-hand side gives
\[
 L_k<\frac{12}{7}L_1\norm{\nabla f(y_k)}.
\]
Substituting this bound into $\alpha_k\norm{\nabla f(y_k)}$ and using $r_k\le r_{\max}$ gives
\begin{align*}
 \alpha_k\norm{\nabla f(y_k)}
 &=\frac{2\norm{\nabla f(y_k)}}{5L_k r_k}\\
 &>\frac{2\cdot 7}{5\cdot 12\,L_1 r_k}\\
 &\ge\frac{7}{30L_1 r_{\max}}.
\end{align*}
By~\eqref{eq:sum-energy}, $\sum_{k=0}^{K-1}\alpha_k^2\norm{\nabla f(y_k)}^2\le 9R^2$,
so the number of iterations in Case~4 is strictly less than
\[
 \frac{9R^2}{\bigl(7/(30L_1 r_{\max})\bigr)^2}
 =\frac{8100}{49}(L_1R)^2r_{\max}^2 .
\]
\end{itemize}

We now bound the combined iteration count in Cases~2 and~4 for the choice of $r_{\max}$
in Algorithm~\ref{alg:second}.
\begin{itemize}
\item If $r_{\max}=1/2$, the first argument attains the minimum in the definition of $r_{\max}$, so
\[
 \frac12\le\frac17\biggl(\frac{\log(15\Delta/\varepsilon)}{(L_1R)^2}\biggr)^{1/3},
 \qquad\text{equivalently}\qquad
 (L_1R)^2\le\frac{8}{343}\log\frac{15\Delta}{\varepsilon}.
\]
Substituting $r_{\max}=1/2$ and this inequality gives the bound for Cases~2 and~4:
\begin{align*}
 \frac{1}{r_{\max}}\log\frac{15\Delta}{\varepsilon}+\frac{8100}{49}(L_1R)^2r_{\max}^2
 &\le 2\log\frac{15\Delta}{\varepsilon}
     +\frac{8100}{49}\cdot\frac{8}{343}\cdot\frac14\log\frac{15\Delta}{\varepsilon}\\
 &=\Bigl(2+\frac{16200}{16807}\Bigr)\log\frac{15\Delta}{\varepsilon}\\
 &<3\log\frac{15\Delta}{\varepsilon}.
\end{align*}
\item If the second argument attains the minimum in the definition of $r_{\max}$, that is,
\[
 r_{\max}=\frac{1}{7}\biggl(\frac{\log(15\Delta/\varepsilon)}{(L_1R)^2}\biggr)^{1/3},
\]
then direct substitution gives
\begin{align*}
 \frac{1}{r_{\max}}\log\frac{15\Delta}{\varepsilon}+\frac{8100}{49}(L_1R)^2r_{\max}^2
 &=\Bigl(7+\frac{8100}{49\cdot 49}\Bigr)\Bigl(L_1R\log\frac{15\Delta}{\varepsilon}\Bigr)^{2/3}\\
 &=\Bigl(7+\frac{8100}{2401}\Bigr)\Bigl(L_1R\log\frac{15\Delta}{\varepsilon}\Bigr)^{2/3}\\
 &<11\Bigl(L_1R\log\frac{15\Delta}{\varepsilon}\Bigr)^{2/3}.
\end{align*}
\end{itemize}
Summing over all four cases shows that $K$ is strictly less than the right-hand side
of~\eqref{eq:count-cond}. This contradiction completes the proof.
\end{proof}

\subsection{Stochastic error bounds under light tails}\label{app:upper-noise}

Fix a successful realization of the first stage on which $\norm{w-x^\ast}\le R$ and
$f(w)-f^\ast\le\Delta=R(\norm{g}+\gamma)$, and let $b=\log(16/\delta)>4$.
Define the filtration, an increasing sequence of $\sigma$-algebras, that records the history available to the method before it
samples $g_{k,2}$ at iteration $k$:
\[
 \F_k=\sigma\bigl(\text{first-stage samples};\ g_{0,1},g_{0,2},\dots,g_{k-1,1},g_{k-1,2};\ g_{k,1}\bigr),
 \qquad k=0,\dots,K-1,
\]
and let $\F_K$ be the complete history of both stages. Then $\alpha_k$ and $v_k$ are
$\F_k$-measurable, and the second stochastic gradient $g_{k,2}$ at iteration $k$ is
independent of $\F_k$. (Subsection~\ref{app:upper-heavy} uses a different filtration
$\mathcal G_k$, with the robust estimate $\widetilde\nabla f(y_k)$ in the role of $g_{k,1}$.)

Padding the sums with zeros to $K$ terms after Algorithm~\ref{alg:second} stops, we obtain
the following deterministic bounds on the weights on every trajectory:
\begin{equation}\label{eq:weight-noise}
 \alpha_k\le\alpha_{\max},\qquad
 \sum_{k=0}^{K-1}\alpha_k\le\frac{3R^2}{\varepsilon},\qquad
 \sum_{k=0}^{K-1}\alpha_k^2\le K\alpha_{\max}^2 .
\end{equation}
To verify the second bound, note that each iteration before stopping satisfies
$A_k<3R^2/(2\varepsilon)$ and $r_k\le 1/2$, so
\[
 \alpha_k\le\frac{A_k r_k}{1-r_k}\le A_k,
\]
and hence even at the last step the cumulative weight satisfies
\[
 \sum_{k=0}^{K-1}\alpha_k\le A_{k+1}=A_k+\alpha_k\le 2A_k<\frac{3R^2}{\varepsilon}.
\]
To control $\norm{v_k-x^\ast}$ without projections, following the induction argument
in~\citealp{gorbunov2020stochastic}, introduce the $\F_k$-measurable indicator
\[
 \chi_k=\one\bigl\{\norm{v_k-x^\ast}\le\sqrt3\,R\bigr\}.
\]

\begin{lemma}[error bounds under light tails]\label{lem:noise-budget}
Let $K\ge\max\{100,\,L_1R+1\}$, choose $\gamma$ and $\alpha_{\max}$ according
to~\eqref{eq:light-params}, and let $b=\log(16/\delta)>4$. Then Algorithms~\ref{alg:first}
and~\ref{alg:second} make at most $3K$ calls in total, and with probability at least
$1-3e^{-b}>1-\delta$ the following hold simultaneously:
\begin{enumerate}
\item[(a)] the conditions of Lemmas~\ref{lem:first} and~\ref{lem:second-energy}, namely
that all individual oracle errors are at most $\gamma$;
\item[(b)] the trajectory bound $\norm{v_m-x^\ast}<\sqrt3\,R$ for every performed
iteration $m$, and the total error bound~\eqref{eq:errors-budget}.
\end{enumerate}
\end{lemma}

\begin{proof}
\begin{enumerate}
\item Count the calls and bound the individual errors.
The first stage makes at most $\lfloor L_1R\rfloor+1\le K$ calls, and the second
makes at most $2K$, two per iteration. The total is therefore at most $3K$ oracle calls.
If $\sigma=0$, all errors vanish. If $\sigma>0$, apply~\eqref{eq:light-tail} and the
union bound over all calls with the choice $\gamma=\sigma\sqrt{b+\log(3eK)}$ from~\eqref{eq:light-params}:
\begin{align*}
 \Prob\bigl\{\exists j:\norm{g(x_j,\xi_j)-\nabla f(x_j)}>\gamma\bigr\}
 &\le 3K\exp\Bigl(1-\frac{\gamma^2}{\sigma^2}\Bigr)\\
 &=3K\exp\bigl(1-b-\log(3eK)\bigr)\\
 &=e^{-b}.
\end{align*}

\item Bound the conditional moment generating functions.
For $\sigma>0$, set $\tilde e_k=g_{k,2}-\nabla f(y_k)$ and consider the random variable
\[
 Z_k=-\frac{\chi_k\ip{\tilde e_k}{v_k-x^\ast}}{\sqrt3\,R\sigma}.
\]
Since $\E[\tilde e_k\mid\F_k]=0$ and $\chi_k\norm{v_k-x^\ast}\le\sqrt3\,R$,
\[
 \E[Z_k\mid\F_k]=0,\qquad
 Z_k^2\le\frac{\chi_k^2\norm{\tilde e_k}^2\norm{v_k-x^\ast}^2}{3R^2\sigma^2}
 \le\frac{\norm{\tilde e_k}^2}{\sigma^2},
\]
so~\eqref{eq:light} gives $\E[e^{Z_k^2}\mid\F_k]\le e$.
Applying the conditional version of Lemma~\ref{lem:sg-mgf} to $Z_k$, with parameter
$\sqrt3\,uR\sigma\alpha_k$ for an arbitrary $u>0$, gives the following bound for the linear term:
\[
 \E\bigl[\exp\bigl(-u\chi_k\alpha_k\ip{\tilde e_k}{v_k-x^\ast}\bigr)\,\big|\,\F_k\bigr]
 =\E\bigl[\exp\bigl(\sqrt3\,uR\sigma\alpha_k Z_k\bigr)\,\big|\,\F_k\bigr]
 \le\exp\bigl(3u^2R^2\sigma^2\alpha_k^2\bigr).
\]
For the quadratic term, set $t_k=\alpha_k^2/\alpha_{\max}^2\in[0,1]$. By conditional
Jensen's inequality for the concave function $x\mapsto x^{t_k}$ and condition~\eqref{eq:light},
\begin{align*}
 \E\biggl[\exp\biggl(\frac{\alpha_k^2\norm{\tilde e_k}^2}{\alpha_{\max}^2\sigma^2}\biggr)\,\bigg|\,\F_k\biggr]
 &=\E\biggl[\Bigl(\exp\frac{\norm{\tilde e_k}^2}{\sigma^2}\Bigr)^{t_k}\,\bigg|\,\F_k\biggr]\\
 &\le\Bigl(\E\bigl[\exp(\norm{\tilde e_k}^2/\sigma^2)\,\big|\,\F_k\bigr]\Bigr)^{t_k}\\
 &\le\exp(t_k)\\
 &=\exp\Bigl(\frac{\alpha_k^2}{\alpha_{\max}^2}\Bigr).
\end{align*}

\item Maximal bounds and the total error $(9/10)R^2$.
Apply Lemma~\ref{lem:exp-bound} to both terms using~\eqref{eq:weight-noise}.
\begin{itemize}
\item For the linear term, let $X_k=-u\chi_k\alpha_k\ip{\tilde e_k}{v_k-x^\ast}$ and
$c_k=3u^2R^2\sigma^2\alpha_k^2$. Then
\[
 \sum_{k=0}^{K-1}c_k
 =3u^2R^2\sigma^2\sum_{k=0}^{K-1}\alpha_k^2
 \le 3u^2R^2\sigma^2K\alpha_{\max}^2 .
\]
By Lemma~\ref{lem:exp-bound}, after dividing by $u>0$, with probability at least $1-e^{-b}$,
\[
 \max_{1\le m\le K}\sum_{k=0}^{m-1} -\chi_k\alpha_k\ip{\tilde e_k}{v_k-x^\ast}
 \le 3uR^2\sigma^2K\alpha_{\max}^2+\frac{b}{u}.
\]
Choosing the optimal value
\[
 u=\frac{\sqrt b}{\sqrt3\,R\sigma\alpha_{\max}\sqrt K},
\]
we obtain, with probability at least $1-e^{-b}$,
\[
 \max_{1\le m\le K}\sum_{k=0}^{m-1} -\chi_k\alpha_k\ip{\tilde e_k}{v_k-x^\ast}
 \le 2\sqrt3\,R\sigma\alpha_{\max}\sqrt{Kb}.
\]

\item For the quadratic term, let $X_k=\alpha_k^2\norm{\tilde e_k}^2/(\alpha_{\max}^2\sigma^2)$
and $c_k=\alpha_k^2/\alpha_{\max}^2$. By~\eqref{eq:weight-noise},
$\sum_{k=0}^{K-1}c_k\le K$, so Lemma~\ref{lem:exp-bound} gives, after multiplying by
$\alpha_{\max}^2\sigma^2$, with probability at least $1-e^{-b}$,
\[
 \sum_{k=0}^{K-1}\alpha_k^2\norm{\tilde e_k}^2
 \le\sigma^2\alpha_{\max}^2(K+b).
\]
\end{itemize}
Substituting $\alpha_{\max}=R/(4\sigma\sqrt{Kb})$ from~\eqref{eq:light-params} and using
$b>4$ and $K\ge100$ gives, simultaneously for all $m=1,\dots,K$,
\begin{align}
 \sum_{k=0}^{m-1}\Bigl(-\chi_k\alpha_k\ip{\tilde e_k}{v_k-x^\ast}+\frac{11}{6}\alpha_k^2\norm{\tilde e_k}^2\Bigr)
 &\le 2\sqrt3\,R\sigma\alpha_{\max}\sqrt{Kb}+\frac{11}{6}\sigma^2\alpha_{\max}^2(K+b) \nonumber\\
 &=\frac{\sqrt3}{2}R^2+\frac{11}{6}\cdot\frac{R^2}{16Kb}(K+b) \nonumber\\
 &=\biggl(\frac{\sqrt3}{2}+\frac{11}{96}\Bigl(\frac1b+\frac1K\Bigr)\biggr)R^2 \nonumber\\
 &<\biggl(\frac{\sqrt3}{2}+\frac{11}{96}\cdot\frac{26}{100}\biggr)R^2 \nonumber\\
 &<\frac{9}{10} R^2 . \label{eq:prefix-budget}
\end{align}

\item Induction along the trajectory.
On the intersection of the three events from Steps~1 and~3, which has probability at least
$1-3e^{-b}>1-\delta$, the conditions of Lemmas~\ref{lem:first} and~\ref{lem:second-energy}
and bound~\eqref{eq:prefix-budget} hold. We show by induction that
$\norm{v_m-x^\ast}<\sqrt3\,R$ for every performed iteration $m$.
\begin{itemize}
\item Base case, $m=0$.
By Lemma~\ref{lem:first},
\[
 \norm{v_0-x^\ast}=\norm{w-x^\ast}\le R<\sqrt3\,R.
\]
\item Induction step.
Suppose $\norm{v_k-x^\ast}\le\sqrt3\,R$ for all $k<m$. Then $\chi_0=\dots=\chi_{m-1}=1$.
Summing~\eqref{eq:second-energy} over $k=0,\dots,m-1$ and using
$\mathcal E(A_0,x_0,v_0)\le(3/5)R^2$ and~\eqref{eq:prefix-budget} gives
\begin{align*}
 \frac12\norm{v_m-x^\ast}^2
 &\le\mathcal E(A_m,x_m,v_m)\\
 &<\mathcal E(A_0,x_0,v_0)+\frac{9}{10} R^2\\
 &\le\frac35 R^2+\frac{9}{10} R^2\\
 &=\frac32 R^2,
\end{align*}
so $\norm{v_m-x^\ast}<\sqrt3\,R$.
\end{itemize}
Thus $\chi_k=1$ on every performed iteration, and~\eqref{eq:prefix-budget} implies~\eqref{eq:errors-budget}.\qedhere
\end{enumerate}
\end{proof}

\paragraph{Independence}
Independence of $g_{k,2}$ from $g_{k,1}$ is essential when $\sigma>0$. Reusing the
same response in the branch $\alpha_k=2/(5L_k r_k)$ pairs a larger response with a smaller
$\alpha_k$, giving $\E[-\alpha_k(g_{k,1}-\nabla f(y_k))]>0$, and the bias accumulates
along the trajectory. For $\sigma=0$, the same response can be reused.

\subsection{Number of oracle calls}\label{app:upper-total}

\paragraph{Rescaling}
Consider the change of variables and oracle rescaling
\[
 \tilde f(y)=\frac{f(x^0+Ry)}{\varepsilon},\qquad
 \tilde g(y,\xi)=\frac{R}{\varepsilon}\,g(x^0+Ry,\xi).
\]
This transformation takes $(L_0,L_1,R,\sigma,\varepsilon)$ to
$(L_0R^2/\varepsilon,\,L_1R,\,1,\,\sigma R/\varepsilon,\,1)$ and preserves membership
in the class. We may therefore assume $R=1$ and $\varepsilon=1$. Replacing $L_1$ by
$\max\{L_1,1/R\}$ adds at most one to $S$, so we take $L_1\ge1$ and $b=\log(16/\delta)>4$.
(We use the same rescaling in Subsection~\ref{app:upper-heavy} and Appendix~\ref{app:heavy}.)

\begin{proof}[Proof of Theorem~\ref{thm:upper}\proofup{thm:upper}]
\begin{enumerate}
\item Fix the parameters and the good event.
Set
\[
 S=1+\sqrt{L_0}+L_1+\sigma^2b\ge 2,\qquad
 K=\lceil 75S\rceil\ge 150 .
\]
By Lemma~\ref{lem:noise-budget}, there are at most $3K=O(S)$ calls in total. With
probability at least $1-3e^{-b}>1-\delta$, the conditions of Lemmas~\ref{lem:first}
and~\ref{lem:second-energy} and bound~\eqref{eq:errors-budget} hold.
If $\Delta\le1$, the method stops after the first stage with $f(w)-f^\ast\le1$.
Assume henceforth that $\Delta>1$ and verify condition~\eqref{eq:count-cond}.

\item Introduce the normalized fractions
\[
 x=\frac{\sqrt{L_0}}{S},\qquad
 y=\frac{L_1}{S},\qquad
 z=\frac{\sigma^2b}{S}.
\]
The definitions of $S$ and $K$ give
\[
 x+y+z\le 1,\qquad
 S\le\frac{K}{75},\qquad
 K=\lceil 75S\rceil\le 76S.
\]

\item Bound the threshold $\gamma$ and initial optimality gap $\Delta$.
Using $b>4$ and $\sigma^2 b=zS$ gives the following bound on $\gamma$:
\begin{align*}
 \gamma
 &=\sigma\sqrt{b+\log(3eK)}\\
 &=\sqrt{\sigma^2 b\Bigl(1+\frac{\log(3eK)}{b}\Bigr)}\\
 &\le\sqrt{zS\Bigl(1+\frac14\log(3eK)\Bigr)}.
\end{align*}
Next bound $\gamma/S^2$. Since $z\le 1$ and $K\le 76S$,
\[
 \frac{\gamma}{S^2}
 \le\sqrt{\frac{1+\frac14\log(228eS)}{S^3}}.
\]
The function $h(S)=\bigl(1+(1/4)\log(228eS)\bigr)/S^3$ is strictly decreasing for $S\ge 2$, since
\[
 h'(S)=\frac{\frac14-3-\frac34\log(228eS)}{S^4}<0,
\]
so for all $S\ge2$,
\[
 \frac{\gamma}{S^2}
 \le\sqrt{\frac{1+\frac14\log(456e)}{8}}
 <0{,}590 .
\]
Substitute this bound into $\Delta\le H+\gamma$ from Lemma~\ref{lem:first}.
Using $L_0\le S^2$, $L_1\ge 1$, and the fact that $u\mapsto(u+1)e^{-u}$ is decreasing
for $u=2\sqrt{L_1}\ge2$ (so $(2\sqrt{L_1}+1)e^{-2\sqrt{L_1}}\le 3e^{-2}$), we obtain
\begin{align*}
 15\Delta
 &\le 15\Bigl(\frac{L_0}{L_1}\exp\bigl(1+2\sqrt{L_1}\bigr)+(2\sqrt{L_1}+1)\gamma\Bigr)\\
 &\le 15\Bigl(e+(2\sqrt{L_1}+1)e^{-2\sqrt{L_1}}\cdot\frac{\gamma}{S^2}\Bigr)S^2 e^{2\sqrt{L_1}}\\
 &\le 15\bigl(e+3e^{-2}\cdot 0{,}590\bigr)S^2 e^{2\sqrt{L_1}}\\
 &<45\,S^2 e^{2\sqrt{L_1}}\\
 &\le\frac{45}{75^2}K^2 e^{2\sqrt{L_1}}\\
 &=\frac{K^2}{125}\,e^{2\sqrt{L_1}}.
\end{align*}
Taking logarithms gives
\[
 \log(15\Delta)\le 2\sqrt{L_1}+2\log K-\log 125 .
\]

\item Divide condition~\eqref{eq:count-cond} by $K$ and bound each of the four terms
on the right by substituting $L_0=x^2S^2$, $L_1=yS$, $\sigma^2b=zS$, and $S\le K/75$.
The three elementary functions
\[
 \frac{2\log K-\log 125}{K},\qquad
 \frac{(2\log K-\log 125)^{2/3}}{K^{1/3}},\qquad
 \frac{1+\frac14\log(3eK)}{K}
\]
are strictly decreasing for $K\ge150$. The first two reach their maxima at
$e\sqrt{125}<31$ and $e^2\sqrt{125}<83$, respectively, and the derivative of the third
is negative for all $K\ge1$. Thus each attains its maximum on $K\ge150$ at $K=150$.

\begin{itemize}
\item First term:
\begin{align*}
 \frac{3}{2K\alpha_{\max}}
 &=\frac{6\sigma\sqrt{Kb}}{K}
  =6\sqrt{\frac{zS}{K}}
  \le\frac{6}{\sqrt{75}}\sqrt z
  \le 0{,}693\sqrt z .
\end{align*}

\item Second term:
\begin{align*}
 \frac{3\log(15\Delta)}{K}
 &\le\frac{3(2\log K-\log 125)}{K}+\frac{6\sqrt{yS}}{K}\\
 &\le\frac{3(2\log 150-\log 125)}{150}+\frac{6}{\sqrt{75\cdot 150}}\sqrt y\\
 &\le 0{,}104+0{,}057\sqrt y .
\end{align*}

\item Third term. Subadditivity, $(a+b)^{2/3}\le a^{2/3}+b^{2/3}$, gives
\begin{align*}
 \frac{11\bigl(L_1\log(15\Delta)\bigr)^{2/3}}{K}
 &\le\frac{11\bigl(2L_1^{3/2}+L_1(2\log K-\log 125)\bigr)^{2/3}}{K}\\
 &\le\frac{11\cdot 2^{2/3}\,L_1}{K}+\frac{11\,L_1^{2/3}(2\log K-\log 125)^{2/3}}{K}\\
 &\le\frac{11\cdot 2^{2/3}}{75}\,y
     +\frac{11}{75^{2/3}}\cdot\frac{(2\log 150-\log 125)^{2/3}}{150^{1/3}}\,y^{2/3}\\
 &\le 0{,}233\,y+0{,}350\,y^{2/3}.
\end{align*}

\item Fourth term. Using $\sqrt{a+b}\le\sqrt a+\sqrt b$ and the bound on $\gamma$ from Step~3 gives
\begin{align*}
 \frac{9\sqrt{L_0+2L_1\gamma}}{K}
 &\le\frac{9\sqrt{L_0}}{K}+\frac{9\sqrt{2L_1\gamma}}{K}\\
 &\le\frac{9xS}{K}
     +\frac{9\sqrt2}{K}\,y^{1/2}z^{1/4}S^{3/4}\Bigl(1+\frac14\log(3eK)\Bigr)^{1/4}\\
 &\le\frac{9}{75}\,x
     +\frac{9\sqrt2}{75^{3/4}}\Bigl(\frac{1+\frac14\log(450e)}{150}\Bigr)^{1/4}y^{1/2}z^{1/4}\\
 &\le 0{,}120\,x+0{,}185\,y^{1/2}z^{1/4}.
\end{align*}
\end{itemize}

\item Bound both branches of the maximum in~\eqref{eq:count-cond} by linear combinations
of $x,y,z$. The arithmetic--geometric mean inequality gives the following upper bounds:
\[
 \sqrt z\le\frac45 z+\frac{5}{16},\qquad
 \sqrt y\le y+\frac14,\qquad
 y^{2/3}\le\frac23 y+\frac13,\qquad
 y^{1/2}z^{1/4}\le\frac12 y+\frac14 z+\frac14 .
\]
Substituting these into the two branches of the maximum in~\eqref{eq:count-cond} gives,
for the branch with the second term,
\begin{align*}
 &0{,}693\Bigl(\frac45 z+\frac{5}{16}\Bigr)
  +0{,}104+0{,}057\Bigl(y+\frac14\Bigr)
  +0{,}120\,x+0{,}185\Bigl(\frac12 y+\frac14 z+\frac14\Bigr)\\
 &\qquad\le 0{,}382+0{,}120\,x+0{,}150\,y+0{,}601\,z\\
 &\qquad\le 0{,}382+0{,}601(x+y+z)\\
 &\qquad\le 0{,}983<1,
\end{align*}
and for the branch with the third term,
\begin{align*}
 &0{,}693\Bigl(\frac45 z+\frac{5}{16}\Bigr)
  +0{,}233\,y+0{,}350\Bigl(\frac23 y+\frac13\Bigr)
  +0{,}120\,x+0{,}185\Bigl(\frac12 y+\frac14 z+\frac14\Bigr)\\
 &\qquad\le 0{,}380+0{,}120\,x+0{,}559\,y+0{,}601\,z\\
 &\qquad\le 0{,}380+0{,}601(x+y+z)\\
 &\qquad\le 0{,}981<1 .
\end{align*}
Thus condition~\eqref{eq:count-cond} holds, and Lemma~\ref{lem:second-count} shows that
Algorithm~\ref{alg:second} returns a point with optimality gap at most $1$. Undoing the
rescaling to $(L_0R^2/\varepsilon,\,L_1R,\,\sigma R/\varepsilon)$ completes the proof.\qedhere
\end{enumerate}
\end{proof}

\subsection{Analysis of the finite-moment oracle}\label{app:upper-heavy}

We prove convergence of the method of Subsection~\ref{sec:heavy-upper} under a finite
$p$th moment and small bias. Appendix~\ref{app:heavy} completes the proof of
Theorem~\ref{thm:heavy-moderate}. Suppose the raw response $U$ at $x$ satisfies
\[
 \E\norm{U-\nabla f(x)}^p\le\sigma_p^p,\qquad
 \norm{\E U-\nabla f(x)}\le\varrho .
\]
Rescale to $R=1$ and $\varepsilon=1$ as in Subsection~\ref{app:upper-total}. Assume
$L_1\ge1$, $b=\log(16/\delta)>4$, and $\varrho\le 1/32$, and set
\[
 q=\frac{p}{p-1},\qquad
 S_p=1+\sqrt{L_0}+L_1+\sigma_p^q b,\qquad
 K=\lceil C_{p,a}S_p\rceil .
\]
The parameters~\eqref{eq:clip-params} then become
\[
 T=\frac{K}{64b},\qquad
 \gamma=\frac T2,\qquad
 \tau=2T,\qquad
 \alpha_{\max}=\frac3K .
\]
For $k=0,\dots,K-1$, let $\mathcal G_k$ be the $\sigma$-algebra generated by the samples
from the first stage and from iterations $0,\dots,k-1$ of the second stage, together with
the estimate $\widetilde\nabla f(y_k)$ at iteration $k$. Then $\widetilde\nabla f(y_k)$,
$\alpha_k$, and $v_k$ are $\mathcal G_k$-measurable, and the fresh independent response
$U_k$ is independent of $\mathcal G_k$. (The filtration $\mathcal G_k$ is analogous to
$\F_k$ in Subsection~\ref{app:upper-noise}, with the robust estimate $\widetilde\nabla f(y_k)$
in place of $g_{k,1}$.)

\begin{lemma}[accuracy of the smallest-ball estimator]\label{lem:small-ball}
Suppose $\widetilde\nabla f(x)$ is formed from $2m_0-1$ independent responses as in
Subsection~\ref{sec:heavy-upper}. Then for every $x$,
\[
 \Prob\bigl\{\norm{\widetilde\nabla f(x)-\nabla f(x)}>\gamma\bigr\}
 \le\Bigl[4\Bigl(\frac{6\sigma_p}{T}\Bigr)^p\Bigr]^{m_0}.
\]
In particular, for the choice of $m_0$ in Subsection~\ref{sec:heavy-upper}, the probability
that any of the at most $2K$ estimates $\widetilde\nabla f$ across both stages has error
greater than $\gamma$ is at most $e^{-b}$.
\end{lemma}

\begin{proof}
\begin{itemize}
\item Geometry of the selected ball.
If at least $m_0$ of the $2m_0-1$ responses $U_1,\dots,U_{2m_0-1}$ fall in
$B(\nabla f(x),\gamma/3)$, any two such responses are at distance at most $2\gamma/3$.
Thus a ball of radius at most $2\gamma/3$ centered at any of them contains at least $m_0$
responses. The selected ball, centered at $\widetilde\nabla f(x)$, therefore also has
radius at most $2\gamma/3$. Each of the two balls contains at least $m_0$ of the $2m_0-1$
responses, so they share at least one response $U_l$. The triangle inequality gives
\begin{align*}
 \norm{\widetilde\nabla f(x)-\nabla f(x)}
 &\le\norm{\widetilde\nabla f(x)-U_l}+\norm{U_l-\nabla f(x)}\\
 &\le\frac23\gamma+\frac13\gamma\\
 &=\gamma .
\end{align*}

\item Markov's inequality and the union bound.
For each response $U_j$, Markov's inequality and $\gamma=T/2$ give
\begin{align*}
 \Prob\Bigl\{\norm{U_j-\nabla f(x)}>\frac\gamma3\Bigr\}
 &\le\frac{\E\norm{U_j-\nabla f(x)}^p}{(\gamma/3)^p}\\
 &\le\Bigl(\frac{3\sigma_p}{\gamma}\Bigr)^p\\
 &=\Bigl(\frac{6\sigma_p}{T}\Bigr)^p.
\end{align*}
For the condition in the first item to fail, at least $m_0$ of the $2m_0-1$ independent
responses must lie outside $B(\nabla f(x),\gamma/3)$. Using
$\binom{2m_0-1}{m_0}\le 4^{m_0}$ gives
\begin{align*}
 \Prob\bigl\{\norm{\widetilde\nabla f(x)-\nabla f(x)}>\gamma\bigr\}
 &\le\binom{2m_0-1}{m_0}\Bigl(\frac{6\sigma_p}{T}\Bigr)^{pm_0}\\
 &\le\Bigl[4\Bigl(\frac{6\sigma_p}{T}\Bigr)^p\Bigr]^{m_0}.
\end{align*}
The two stages together form at most $(\lfloor L_1\rfloor+1)+K\le 2K$ estimates
$\widetilde\nabla f$. For the choice of $m_0$ in Subsection~\ref{sec:heavy-upper}, the union bound gives
\[
 2K\Bigl[4\Bigl(\frac{6\sigma_p}{T}\Bigr)^p\Bigr]^{m_0}
 \le\frac{\delta}{16}
 =e^{-b}.\qedhere
\]
\end{itemize}
\end{proof}

\begin{lemma}[moments and bias of the clipped gradient]\label{lem:clip}
Let $g_{k,2}=\Pi_{B(\widetilde\nabla f(y_k),T)}(U_k)$ and $\tilde e_k=g_{k,2}-\nabla f(y_k)$.
On the event $\norm{\widetilde\nabla f(y_k)-\nabla f(y_k)}\le T/2$, the following hold almost surely:
\begin{gather}
 \norm{\tilde e_k}\le\min\bigl\{\norm{U_k-\nabla f(y_k)},\,2T\bigr\},\qquad
 \norm{\tilde e_k-\E[\tilde e_k\mid\mathcal G_k]}\le 2T, \nonumber\\
 \E\bigl[\norm{\tilde e_k}^2\mid\mathcal G_k\bigr]\le(2T)^{2-p}\sigma_p^p, \label{eq:clip-moment}\\
 \norm{\E[\tilde e_k\mid\mathcal G_k]}\le\varrho+\Bigl(\frac2T\Bigr)^{p-1}\sigma_p^p . \label{eq:clip-bias}
\end{gather}
\end{lemma}

\begin{proof}
If $\norm{\widetilde\nabla f(y_k)-\nabla f(y_k)}\le T/2$, the true gradient
$\nabla f(y_k)$ lies in the clipping ball $B(\widetilde\nabla f(y_k),T)$ of diameter $2T$.
Since Euclidean projection onto a convex set is nonexpansive,
\[
 \norm{\tilde e_k}
 =\norm{\Pi_{B(\widetilde\nabla f(y_k),T)}(U_k)-\Pi_{B(\widetilde\nabla f(y_k),T)}(\nabla f(y_k))}
 \le\min\bigl\{\norm{U_k-\nabla f(y_k)},\,2T\bigr\},
\]
and since $g_{k,2}$ and $\E[g_{k,2}\mid\mathcal G_k]$ both lie in a ball of diameter $2T$,
\[
 \norm{\tilde e_k-\E[\tilde e_k\mid\mathcal G_k]}
 =\norm{g_{k,2}-\E[g_{k,2}\mid\mathcal G_k]}
 \le 2T .
\]
The bounds $\norm{\tilde e_k}\le 2T$ and $\norm{\tilde e_k}\le\norm{U_k-\nabla f(y_k)}$
immediately give~\eqref{eq:clip-moment}:
\begin{align*}
 \E\bigl[\norm{\tilde e_k}^2\mid\mathcal G_k\bigr]
 &=\E\bigl[\norm{\tilde e_k}^{2-p}\norm{\tilde e_k}^p\mid\mathcal G_k\bigr]\\
 &\le (2T)^{2-p}\,\E\bigl[\norm{U_k-\nabla f(y_k)}^p\mid\mathcal G_k\bigr]\\
 &\le (2T)^{2-p}\sigma_p^p .
\end{align*}
To bound the bias in~\eqref{eq:clip-bias}, note that the triangle inequality gives
\begin{align*}
 \norm{g_{k,2}-U_k}
 &=\bigl(\norm{U_k-\widetilde\nabla f(y_k)}-T\bigr)_+\\
 &\le\bigl(\norm{U_k-\nabla f(y_k)}+\norm{\nabla f(y_k)-\widetilde\nabla f(y_k)}-T\bigr)_+\\
 &\le\Bigl(\norm{U_k-\nabla f(y_k)}-\frac{T}{2}\Bigr)_+.
\end{align*}
For every $u\ge0$ and $p\in(1,2]$, we have
\[
 \Bigl(u-\frac{T}{2}\Bigr)_+
 \le\Bigl(\frac{2}{T}\Bigr)^{p-1}u^p
\]
(the left-hand side vanishes when $u\le T/2$, and when $u>T/2$,
$u-T/2<u<(2/T)^{p-1}u^p$). Consequently,
\begin{align*}
 \norm{\E[\tilde e_k\mid\mathcal G_k]}
 &=\norm{\E[U_k\mid\mathcal G_k]-\nabla f(y_k)+\E[g_{k,2}-U_k\mid\mathcal G_k]}\\
 &\le\norm{\E[U_k\mid\mathcal G_k]-\nabla f(y_k)}+\E\bigl[\norm{g_{k,2}-U_k}\mid\mathcal G_k\bigr]\\
 &\le\varrho+\Bigl(\frac2T\Bigr)^{p-1}\E\bigl[\norm{U_k-\nabla f(y_k)}^p\mid\mathcal G_k\bigr]\\
 &\le\varrho+\Bigl(\frac2T\Bigr)^{p-1}\sigma_p^p .\qedhere
\end{align*}
\end{proof}

\begin{proposition}[convergence under a finite moment]\label{prop:heavy-upper}
Suppose $b\le 2a\log(e+S_p)$ and $\varrho\le 1/32$. For a sufficiently large constant
$C_{p,a}$ depending only on $p$ and $a$, the method in Subsection~\ref{sec:heavy-upper}
returns a $1$-solution with probability at least $1-3e^{-b}>1-\delta$ and uses at most
$O_{p,a}(S_p)$ oracle calls on each trajectory.
\end{proposition}

\begin{proof}
We split the proof into four steps (cf.\ \citealp{gasnikov2016stochastic,puchkin2024breaking}).
\begin{enumerate}
\item Bound the noise terms using martingale inequalities.
Introduce the $\mathcal G_k$-measurable indicator
\[
 \chi_k=\one\bigl\{\norm{v_k-x^\ast}\le\sqrt3\ \text{and}\ \norm{\widetilde\nabla f(y_k)-\nabla f(y_k)}\le\gamma\bigr\},
\]
which adds an accuracy condition on $\widetilde\nabla f(y_k)$ to the indicator in
Subsection~\ref{app:upper-noise}. Since the event defining $\chi_k$ is
$\mathcal G_k$-measurable, the bounds in Lemma~\ref{lem:clip} apply almost surely to
$\chi_k\tilde e_k$, and $\norm{\chi_k\tilde e_k}\le 2T$ and
$\chi_k\norm{v_k-x^\ast}\le\sqrt3$ hold almost surely.
\begin{itemize}
\item Bias term. By~\eqref{eq:weight-noise} and~\eqref{eq:clip-bias}, for every $m\le K$,
\begin{align*}
 \sum_{k=0}^{m-1} -\chi_k\alpha_k\ip{\E[\tilde e_k\mid\mathcal G_k]}{v_k-x^\ast}
 &\le\sqrt3\Bigl(\sum_{k=0}^{K-1}\alpha_k\Bigr)\Bigl(\varrho+\Bigl(\frac2T\Bigr)^{p-1}\sigma_p^p\Bigr)\\
 &\le 3\sqrt3\,\varrho+3\sqrt3\Bigl(\frac2T\Bigr)^{p-1}\sigma_p^p .
\end{align*}

\item For the centered term, let
\[
 Z_k=-\chi_k\alpha_k\ip{\tilde e_k-\E[\tilde e_k\mid\mathcal G_k]}{v_k-x^\ast}.
\]
Then $\E[Z_k\mid\mathcal G_k]=0$, and by Lemma~\ref{lem:clip}, with $\alpha_{\max}=3/K$
and $T=K/(64b)$, almost surely
\[
 |Z_k|
 \le\sqrt3\,\alpha_{\max}\cdot 2T
 =2\sqrt3\cdot\frac3K\cdot\frac{K}{64b}
 =\frac{3\sqrt3}{32\,b}.
\]
For the sum of conditional variances,~\eqref{eq:clip-moment} and~\eqref{eq:weight-noise} give
\begin{align*}
 \sum_{k=0}^{K-1}\E[Z_k^2\mid\mathcal G_k]
 &\le 3\sum_{k=0}^{K-1}\alpha_k^2\,\E\bigl[\norm{\tilde e_k}^2\mid\mathcal G_k\bigr]\\
 &\le 3(2T)^{2-p}\sigma_p^p\sum_{k=0}^{K-1}\alpha_k^2\\
 &\le 3(2T)^{2-p}\sigma_p^p K\alpha_{\max}^2=:V_0 .
\end{align*}
Applying Lemma~\ref{lem:bernstein} with $M=3\sqrt3/(32b)$ gives, with probability at least $1-e^{-b}$,
\[
 \max_{1\le m\le K}\sum_{k=0}^{m-1} Z_k
 \le\sqrt{2V_0b}+\frac{Mb}{3}
 =\sqrt{2V_0b}+\frac{\sqrt3}{32} .
\]

\item For the quadratic term, $\alpha_k\le\alpha_{\max}$ and
$\norm{\chi_k\tilde e_k}\le 2T=\tau$ ensure that
$\alpha_k^2\norm{\chi_k\tilde e_k}^2/(\alpha_{\max}^2\tau^2)$ lies in $[0,1]$.
Convexity of the exponential ($e^u\le 1+(e-1)u$ for $u\in[0,1]$),
bound~\eqref{eq:clip-moment}, and $1+v\le e^v$ give
\begin{align*}
 \E\biggl[\exp\biggl(\frac{\alpha_k^2\norm{\chi_k\tilde e_k}^2}{\alpha_{\max}^2\tau^2}\biggr)\,\bigg|\,\mathcal G_k\biggr]
 &\le 1+\frac{(e-1)\alpha_k^2\,\E\bigl[\norm{\chi_k\tilde e_k}^2\mid\mathcal G_k\bigr]}{\alpha_{\max}^2\tau^2}\\
 &\le 1+\frac{(e-1)\alpha_k^2(2T)^{2-p}\sigma_p^p}{\alpha_{\max}^2\tau^2}\\
 &\le\exp\biggl(\frac{(e-1)\alpha_k^2(2T)^{2-p}\sigma_p^p}{\alpha_{\max}^2\tau^2}\biggr).
\end{align*}
By Lemma~\ref{lem:exp-bound} and~\eqref{eq:weight-noise}, with probability at least $1-e^{-b}$,
\[
 \sum_{k=0}^{K-1}\alpha_k^2\norm{\chi_k\tilde e_k}^2
 \le (e-1)(2T)^{2-p}\sigma_p^p K\alpha_{\max}^2+\alpha_{\max}^2\tau^2b .
\]
\end{itemize}

\item Combine the bounds and use induction along the trajectory.
Substitute $T=K/(64b)$, $\tau=2T=K/(32b)$, and $\alpha_{\max}=3/K$ into all the
quantities from Step~1 and express them in terms of $\sigma_p^q b/K\le 1/C_{p,a}$,
using $q(p-1)=p$:
\begin{gather*}
 V_0b
 =3\Bigl(\frac{K}{32b}\Bigr)^{2-p}\sigma_p^p\cdot\frac{9}{K}\cdot b
 =27\cdot 32^{-(2-p)}\Bigl(\frac{\sigma_p^q b}{K}\Bigr)^{p-1},\\[4pt]
 (2T)^{2-p}\sigma_p^p K\alpha_{\max}^2
 =\frac{V_0}{3},\\[4pt]
 \Bigl(\frac2T\Bigr)^{p-1}\sigma_p^p
 =\Bigl(\frac{128b}{K}\Bigr)^{p-1}\sigma_p^p
 =128^{p-1}\Bigl(\frac{\sigma_p^q b}{K}\Bigr)^{p-1},\\[4pt]
 \frac{11}{6}\alpha_{\max}^2\tau^2b
 =\frac{11}{6}\cdot\frac{9}{K^2}\cdot\frac{K^2}{1024\,b^2}\cdot b
 =\frac{33}{2048\,b}
 <\frac{1}{200}.
\end{gather*}
On the intersection of the three events from Lemma~\ref{lem:small-ball} and Step~1,
which has probability at least $1-3e^{-b}>1-\delta$, the conditions $\varrho\le 1/32$
and $b>4$ give, for every $m=1,\dots,K$,
\begin{align*}
 &\sum_{k=0}^{m-1}\Bigl(-\chi_k\alpha_k\ip{\tilde e_k}{v_k-x^\ast}
 +\frac{11}{6}\alpha_k^2\norm{\chi_k\tilde e_k}^2\Bigr)\\
 &\qquad\le 3\sqrt3\,\varrho+\Bigl(\sqrt{2V_0b}+\frac{\sqrt3}{32}\Bigr)
     +\frac{11}{6}\alpha_{\max}^2\tau^2b
     +3\sqrt3\Bigl(\frac2T\Bigr)^{p-1}\sigma_p^p+\frac{11(e-1)}{18}V_0\\
 &\qquad\le\frac{\sqrt3}{8}+\frac{1}{200}+O_p\bigl(C_{p,a}^{-(p-1)/2}\bigr)\\
 &\qquad<\frac{9}{10}
\end{align*}
for sufficiently large $C_{p,a}$. As in Step~4 of the proof of Lemma~\ref{lem:noise-budget},
induction over $m=0,1,\dots,K$, together with the accuracy of all estimates
$\widetilde\nabla f$ from Lemma~\ref{lem:small-ball}, gives $\norm{v_m-x^\ast}<\sqrt3$
and $\chi_k=1$ at every performed iteration. This yields~\eqref{eq:errors-budget}.

\item Verify condition~\eqref{eq:count-cond} by bounding all terms on its right-hand side
at $R=1$ and $\varepsilon=1$.
\begin{itemize}
\item For the first term, substituting $\alpha_{\max}=3/K$ gives
\[
 \frac{3}{2\alpha_{\max}}=\frac{K}{2}.
\]
\item For the second and third terms, Lemma~\ref{lem:first} gives
\[
 \Delta
 \le\frac{L_0}{L_1}\exp\bigl(1+2\sqrt{L_1}\bigr)+2\sqrt{L_1}\,T,
\]
so $\log(15\Delta)\le 2\sqrt{L_1}+2\log(2K)$ and hence
\[
 \max\Bigl\{3\log(15\Delta),\;11\bigl(L_1\log(15\Delta)\bigr)^{2/3}\Bigr\}
 =O\bigl(S_p+(S_p\log K)^{2/3}\bigr)
 <\frac{K}{4}
\]
for sufficiently large $C_{p,a}$.
\item For the fourth term, $\gamma=T/2$ and $\tau=2T$ give
\[
 L_0+\frac{L_1(3\gamma+\tau)}{2}
 =L_0+\frac74 L_1T
 =L_0+\frac{7L_1K}{256b}
 \le L_0+\frac{L_1K}{32b}.
\]
Taking square roots and using $b>4$ gives
\[
 9\sqrt{L_0+\frac74 L_1T}
 \le 9\sqrt{L_0}+\frac{9}{4\sqrt2}\sqrt{L_1K}
 <\frac{K}{4}
\]
for sufficiently large $C_{p,a}$.
\end{itemize}
Combining the bounds on all four terms shows that condition~\eqref{eq:count-cond}
holds, so Lemma~\ref{lem:second-count} gives a $1$-solution from Algorithm~\ref{alg:second}.

\item Bound $m_0$ and the total number of oracle calls.
\begin{itemize}
\item Case $\sigma_p=0$. No median estimate is needed, and the choice in
Subsection~\ref{sec:heavy-upper} gives $m_0=1$.
\item Base of the power. For $\sigma_p>0$, substitute $T=K/(64b)$. Using $q(p-1)=p$,
$b\le 2a\log(e+S_p)\le 2a\log(e+K)$, and a sufficiently large $C_{p,a}$ gives
\begin{align*}
 4\Bigl(\frac{6\sigma_p}{T}\Bigr)^p
 &=4\cdot 384^p\Bigl(\frac{\sigma_p b}{K}\Bigr)^p\\
 &=4\cdot 384^p\Bigl(\frac{\sigma_p^q b}{K}\Bigr)^{p-1}\frac{b}{K}\\
 &\le 4\cdot 384^p\,C_{p,a}^{-(p-1)}\cdot\frac{2a\log(e+K)}{K}\\
 &\le\min\Bigl\{\frac12,\;\frac{C'_{p,a}\log(e+K)}{K}\Bigr\}.
\end{align*}
\item Number $m_0$ of responses in a majority. For some positive constant $c_{p,a}$,
the previous inequality implies
\[
 \log\frac{1}{4(6\sigma_p/T)^p}\ge c_{p,a}\log(e+K),
\]
so the choice of $m_0$ in Subsection~\ref{sec:heavy-upper} and
$b\le 2a\log(e+K)$ give
\[
 m_0
 \le 1+\frac{b+\log(2K)}{c_{p,a}\log(e+K)}
 =O_{p,a}(1).
\]
\item Total number of calls. On every trajectory, the algorithm uses at most
\[
 (2m_0-1)\bigl(\lfloor L_1\rfloor+1+K\bigr)+K=O_{p,a}(S_p)
\]
oracle calls.\qedhere
\end{itemize}
\end{enumerate}
\end{proof}

\section{Proofs for Section~\ref{sec:heavy}}\label{app:heavy}

\begin{proof}[Proof of Theorem~\ref{thm:heavy-moderate}\proofup{thm:heavy-moderate}]
We treat the upper and lower bounds in turn.

\begin{itemize}
\item Upper bound.
Rescale the problem to $R=1$ and $\varepsilon=1$ as in Subsection~\ref{app:upper-total}.
Condition~\eqref{eq:moderate} then becomes
\[
 \log\frac e\delta
 \le a\log\bigl(e+\sqrt{L_0}+L_1+\sigma_p^q\bigr)
 \le a\log(e+S_p),
\]
where $q=p/(p-1)$ and $S_p=1+\sqrt{L_0}+L_1+\sigma_p^q b$. Since $\delta\le 1/4$,
we have $b=\log(16/\delta)<\log(e/\delta)+2\le 2\log(e/\delta)$, so
\[
 b\le 2a\log(e+S_p).
\]
By Proposition~\ref{prop:heavy-upper} with $\varrho=0$, the method of
Subsection~\ref{sec:heavy-upper} returns a $1$-solution with probability at least
$1-3e^{-b}>1-\delta$ and makes at most $O_{p,a}(S_p)$ oracle calls on each trajectory.
Reverting to the original parameters gives the upper bound.

\item Lower bound.
The geometric terms $\sqrt{L_0R^2/\varepsilon}$ and $L_1R$ carry over from
\citet[Theorem~4.10]{rudomanov2026everest} for an exact oracle, which satisfies
Assumption~\ref{asm:heavy} with $\sigma_p=0$. Proposition~\ref{prop:erasure}(a) gives
the statistical term. Both are lower bounds on $1+\mathcal T^\ast_p(\varepsilon,\delta)$,
so their maximum is at least half their sum, as in Section~\ref{sec:lower}.\qedhere
\end{itemize}
\end{proof}

\subsection{Lower bounds (erasure oracle)}\label{app:heavy-erasure}

\begin{proof}[Proof of Proposition~\ref{prop:erasure}\proofup{prop:erasure}]
We prove parts~(a) and~(b) in turn.

\begin{enumerate}
\item Case $1<p\le2$ (part~(a)).
The bound is immediate for $\sigma_p=0$, so assume $\sigma_p>0$. Define
\[
 q=\frac{p}{p-1},\qquad
 s=\frac{\sigma_pR}{\varepsilon},\qquad
 v=\Bigl(\frac{s}{4}\Bigr)^q,\qquad
 r=\frac{v}{1+v}.
\]
When the ratio $s$ is small, $r$ is close to zero and zero responses are rare.
When $s$ is large, $r$ is close to one and informative responses are rare.

\begin{itemize}
\item Check the $p$th moment condition.
Since $1<p\le2$, we have $0<p-1\le1$, and for every $v>0$ the following two inequalities hold:
\[
 \frac{v^p}{1+v}\le\frac{v^p}{v}=v^{p-1},\qquad
 \frac{v}{1+v}\le\min\{1,v\}\le v^{p-1}.
\]
Moreover, the definitions of $v$ and $q=p/(p-1)$ give
\[
 v^{p-1}=\Bigl(\frac{s}{4}\Bigr)^{q(p-1)}=\Bigl(\frac{s}{4}\Bigr)^p.
\]
Substituting $r=v/(1+v)$ and $1-r=1/(1+v)$ into the factor in~\eqref{eq:erasure} gives
\begin{align*}
 r+\frac{r^p}{(1-r)^{p-1}}
 &=\frac{v}{1+v}+\frac{v^p/(1+v)^p}{1/(1+v)^{p-1}}\\
 &=\frac{v+v^p}{1+v}\\
 &\le 2v^{p-1}\\
 &=\frac{2}{4^p}\,s^p\\
 &\le\Bigl(\frac{s}{2}\Bigr)^p,
\end{align*}
where the last inequality follows from $2\le 2^p$ for $p\ge1$. Multiplying by
$(2\varepsilon/R)^p$ and using~\eqref{eq:erasure} gives
\[
 \E\bigl|g(x,\xi)-f_\pm'(x)\bigr|^p
 \le\Bigl(\frac{2\varepsilon}{R}\Bigr)^p\Bigl(\frac{s}{2}\Bigr)^p
 =\sigma_p^p.
\]
Thus the erasure oracle satisfies Assumption~\ref{asm:heavy}.

\item Bound the number of calls from below.
If the method makes at most $N$ calls, pad its history with dummy queries to reach exactly
$N$ calls without changing the output $\hat x$. Let $\mathcal E_0$ be the event that all $N$
responses are zero. Its probability is
\[
 \Prob_+(\mathcal E_0)=\Prob_-(\mathcal E_0)=r^N.
\]
On $\mathcal E_0$, the output $\hat x$ has the same law for both $f_+$ and $f_-$.
By~\eqref{eq:sign}, the sets $\{x:f_+(x)\le\varepsilon\}$ and $\{x:f_-(x)\le\varepsilon\}$
are disjoint, so
\[
 \Prob_+\bigl\{f_+(\hat x)>\varepsilon\bigr\}+\Prob_-\bigl\{f_-(\hat x)>\varepsilon\bigr\}\ge r^N.
\]
Thus for at least one sign the failure probability is at least $r^N/2$.
Since the method returns an $(\varepsilon,\delta)$-solution for both problems,
\[
 2\delta\ge r^N,
\]
and taking logarithms gives
\[
 N\log\frac1r\ge\log\frac1{2\delta}.
\]
To bound the left-hand side, use $\log(1+t)\le t$:
\[
 \log\frac1r=\log\Bigl(1+\frac1v\Bigr)\le\frac1v.
\]
For the right-hand side, note that $2\le\delta^{-1/2}$ and $e<\delta^{-1}$ for $0<\delta\le1/4$, so
\[
 \log\frac1{2\delta}\ge\frac12\log\frac1\delta\ge\frac14\log\frac e\delta .
\]
Combining these bounds gives
\begin{align*}
 N
 &\ge\frac{\log(1/(2\delta))}{\log(1/r)}\\
 &\ge v\log\frac1{2\delta}\\
 &\ge\frac{v}{4}\log\frac e\delta\\
 &=4^{-(q+1)}s^q\log\frac e\delta\\
 &=4^{-(q+1)}\Bigl(\frac{\sigma_pR}{\varepsilon}\Bigr)^{\frac{p}{p-1}}\log\frac e\delta .
\end{align*}
\end{itemize}

\item Case $p=1$ (part~(b)).
For every $r\in(0,1)$, using~\eqref{eq:erasure} with $p=1$ and $|f_\pm'(x)|<2\varepsilon/R$ gives
\begin{align*}
 \E\bigl|g(x,\xi)-f_\pm'(x)\bigr|
 &=2r\,|f_\pm'(x)|\\
 &<\frac{4\varepsilon}{R}\\
 &\le\sigma_1 .
\end{align*}
Thus for each $r\in(0,1)$ the erasure oracle satisfies Assumption~\ref{asm:heavy} with $p=1$.
Using the same event $\mathcal E_0$ of $N$ zero responses, for at least one sign the
failure probability is at least $r^N/2$. Since $N$ is fixed, taking $r\to1$ makes the
lower bound on the worst-case failure probability at least $1/2>\delta$, contradicting
the guarantee of an $(\varepsilon,\delta)$-solution.\qedhere
\end{enumerate}
\end{proof}

\subsection{Responses with small bias and structured noise}\label{app:heavy-structured}

\begin{proof}[Proof of Proposition~\ref{prop:biased}\proofup{prop:biased}]
\begin{enumerate}
\item Apply the method of Subsection~\ref{sec:heavy-upper} to the processed oracle $Q$ with parameters
\[
 p=2,\qquad
 \sigma_p=\sigma_Q,\qquad
 \varrho\le\frac{\varepsilon}{32R}.
\]
\item Rescale the problem to $R=1$ and $\varepsilon=1$ as in Subsection~\ref{app:upper-total}.
Then $\varrho\le 1/32$, and condition~\eqref{eq:moderate-Q} becomes
\[
 b=\log\frac{16}{\delta}\le 2a\log(e+S_2),
\]
where
\[
 S_2=1+\sqrt{L_0}+L_1+\sigma_Q^2 b.
\]
\item By Proposition~\ref{prop:heavy-upper}, the method returns a $1$-solution with
probability at least $1-3e^{-b}>1-\delta$ and makes at most $O_a(S_2)$ processed queries
$Q$. Since each evaluation of $Q$ uses $k$ calls to the original oracle, the total number
of calls is at most $O_a(kS_2)$. Reverting to the original parameters gives the desired bound.\qedhere
\end{enumerate}
\end{proof}

\begin{proof}[Proof of Theorem~\ref{thm:structured}\proofup{thm:structured}]
We verify the assumptions of Proposition~\ref{prop:biased} for each of the two parts.

\begin{enumerate}
\item[(a)] For the coordinatewise median $Q={\rm Med}$ of $k=2m+1$ independent responses,
symmetry of the density gives zero bias, and \citet[Proposition~4.1 and bound~(18)]{puchkin2024breaking}
give
\[
 \varrho=0,\qquad
 \E\norm{{\rm Med}-\nabla f(x)}^2\le(2m+1)\bar\sigma^2=\sigma_Q^2 .
\]
Substituting these parameters into Proposition~\ref{prop:biased} gives the desired complexity bound.

\item[(b)] For the smoothed median of means $Q={\rm SMoM}_{m,n}(\theta)$ of $k=(2m+1)n$
independent responses, the theorem's assumptions give
\[
 \norm{\E Q(x)-\nabla f(x)}\le\frac{\varepsilon}{32R},\qquad
 \E\norm{Q(x)-\nabla f(x)}^2\le\sigma_Q^2 .
\]
For fixed distribution parameters, such an $n=O(R/\varepsilon)$ exists because the bias
decays as $O(1/n)$ \citep[Lemma~4.5]{puchkin2024breaking}. Proposition~\ref{prop:biased}
then yields part~(b).\qedhere
\end{enumerate}
\end{proof}

\clearpage
\section{Summary of known bounds}\label{app:literature}
% Allow formulas to wrap in narrow table columns.
\relpenalty=500 \binoppenalty=700

Table~\ref{tab:literature} collects bounds on the number of stochastic oracle calls
for convex $(L_0,L_1)$-smooth functions on $\R^d$. Throughout, $\Delta$ is a known
upper bound on the initial optimality gap, and
$\lambda=1+\log(1+\Delta/\varepsilon)$.
When $\Delta>\varepsilon$, this is of the same order as the logarithm in
Algorithm~\ref{alg:second}. In the table, $\Delta$ refers to the starting point, and in the
algorithm it refers to the output of the first stage. If only the radius $R$ is known,
$\lambda$ at the starting point can be of order $L_1R$ for fixed $L_0R^2/\varepsilon$.

\begin{center}
\footnotesize
\captionof{table}{Oracle calls for convex $(L_0,L_1)$-smooth functions with stochastic gradients.}
\label{tab:literature}
\renewcommand\arraystretch{1.15}\setlength\tabcolsep{3.5pt}
\newcolumntype{M}[1]{>{\raggedright\arraybackslash}m{#1}}
\renewcommand\tabularxcolumn[1]{m{#1}}
\begin{tabularx}{\linewidth}{@{}M{.21\linewidth}M{.14\linewidth}M{.17\linewidth}Y@{}}
\toprule
Method and reference & Noise & Known & Bound\\
\midrule
Clipped SGD (two samples)\newline\citet[Theorem~1]{gaash2025clippedsgd}
 & light tails
 & $L_0,L_1,R,$ $\sigma,\varepsilon,\delta$
 & $O\bigl(1+(\frac{L_0R^2}{\varepsilon}+(L_1R)^2)\ell_\delta+\frac{\sigma^2R^2}{\varepsilon^2}\ell_\delta^3\bigr)$\\
Clipped SGD\newline\citet[Theorem~2]{chezhegov2025heavytailed}
 & $p$th moment
 & $L_0,L_1,R,\Delta,$ $\sigma_p,p,\varepsilon,\delta$
 & $\widetilde O\bigl(\frac{L_0R^2}{\varepsilon}+(L_1R)^2+(\frac{\sigma_pR}\varepsilon)^{\frac p{p-1}}\max\{L_1R,\log\frac1\delta\}\bigr)$\\
ARC-SG\newline\citet[Theorem~3, Remark~6]{dvinskikh2026localize}
 & light tails
 & $L_0,L_1,R,$ $\sigma,\varepsilon,\delta$
 & $\widetilde O\bigl((1+L_1R)^2+\sqrt{(1+L_1R)\frac{L_0R^2}{\varepsilon}}+(1+L_1R)^3\frac{\sigma^2R^2}{\varepsilon^2}+(1+L_1R)^4\frac{\sigma^2L_1^2}{L_0^2}\bigr)$\\
Clip-SSTM\newline\citet[Theorem~2, Remark~1]{elbakkali2026acceleration}
 & variance
 & $L_0,L_1,R,\Delta,$ $\sigma,\varepsilon,\delta$
 & $O\bigl(\bigl((1+L_1R)[\mu+\log((1+L_1R)H_\Delta)]+\sqrt{\frac{L_0R^2}{\varepsilon}}+\frac{\sigma^2R^2}{\varepsilon^2}\bigr)H_\Delta\bigr)$\\
RCSAG\newline\citet[Theorem~9, Appendix~C]{lobanov2026heavy}
 & variance
 & $L_0,L_1,R,\Delta,$ $\sigma,\varepsilon,\delta$
 & $\widetilde O\bigl(\lambda+\sqrt{\frac{L_0R^2}{\varepsilon}}+L_1R\,J+\frac{\sigma^2R^2}{\varepsilon^2}\bigr)$\\
clipped-SGD with median\newline\citet[Corollary~5.3]{puchkin2024breaking}
 & sym.\ density, $L_1=0$
 & $L_0,R,$ $\bar\sigma,m,\varepsilon,\delta$
 & $\widetilde O\bigl(m\bigl[\frac{L_0R^2}{\varepsilon}+\frac{m\bar\sigma^2R^2}{\varepsilon^2}\bigr]\bigr)$\\
Clipped AdamW$^\ast$\newline\citet[Corollary~5]{kovalev2026nonsmooth}
 & variance
 & $L_0,L_1,R,$ $\sigma,\varepsilon$
 & $\widetilde O\bigl((L_1R)^4+\frac{L_0R^2}{\varepsilon}+\frac{\sigma^2R^2}{\varepsilon^2}\bigr)$\\
Clipped AdamW$^\ast$\newline\citet[Theorem~3]{kovalev2026generalized}
 & variance
 & $L_0,L_1,R,$ $\sigma,\varepsilon$
 & $O\bigl((1+\frac{L_0R^2}{\varepsilon}+(L_1R)^2+\frac{\sigma^2R^2}{\varepsilon^2})(1+L_1R+\log_+\frac{L_0R^2}{\varepsilon})\bigr)$\\
\midrule
\method{RAPPEL} + \method{DRUNK-HUSKY}\newline\textbf{This work}, Theorem~\ref{thm:main}
 & light tails
 & $L_0,L_1,R,$ $\sigma,\varepsilon,\delta$
 & $\Theta\bigl(1+\sqrt{\frac{L_0R^2}{\varepsilon}}+L_1R+\frac{\sigma^2R^2}{\varepsilon^2}\log\frac e\delta\bigr)$\\
\textbf{This work},\newline Theorem~\ref{thm:heavy-moderate}
 & $p$th moment
 & $L_0,L_1,R,$ $\sigma_p,p,\varepsilon,\delta$
 & $\Theta\bigl(1+\sqrt{\frac{L_0R^2}{\varepsilon}}+L_1R+(\frac{\sigma_pR}\varepsilon)^{\frac p{p-1}}\log\frac e\delta\bigr)$ under condition~\eqref{eq:moderate}\\
\textbf{This work},\newline Theorem~\ref{thm:structured}(a)
 & sym.\ density
 & $L_0,L_1,R,$ $\bar\sigma,m,\varepsilon,\delta$
 & $O_a\bigl(m\bigl[1+\sqrt{\frac{L_0R^2}{\varepsilon}}+L_1R+\frac{m\bar\sigma^2R^2}{\varepsilon^2}\log\frac e\delta\bigr]\bigr)$ under condition~\eqref{eq:moderate-Q}\\
\bottomrule
\end{tabularx}
\par\smallskip\raggedright\scriptsize
$^\ast$Guarantee in expectation, $\E f(\hat x)-f^\ast\le\varepsilon$. All other rows
concern $(\varepsilon,\delta)$-solutions. For clipped SGD, $\ell_\delta$ denotes a
logarithm in $1/\delta$ and the problem parameters. For Clip-SSTM,
$\mu=\log(2+\Delta/(L_0R^2))$ and $H_\Delta=\log\bigl(e(2+L_0R^2/\varepsilon+L_1R+\sigma R/\varepsilon+\mu)/\delta\bigr)$.
For RCSAG, $J=\min\bigl\{\lambda,\,1+\log(1+L_1^2\Delta/L_0)\bigr\}$, and the bound follows
from $(H_0,H_1)$-smoothness with $H_0=CL_0$ and $H_1=CL_1^2$, using the ball $B(x^0,R)$
as the projection set and only the uniform noise term of the oracle model.
\citet{elbakkali2026acceleration} and \citet{lobanov2026heavy} also allow a moment of
order $p\in(1,2]$. We show the case $p=2$. Lower bounds in the rows labeled ``This work''
hold for $4\varepsilon\le L_0R^2$ and $\delta\le1/4$. Both bounds have no extra logarithmic
factors \citep[for the geometric part, see][Theorem~4.10]{rudomanov2026everest}.
For the median, $m>3/\min_j\beta_j$ and $\bar\sigma$ is defined in~\eqref{eq:median-var}.
\end{center}

\subsection{Guarantees for clipped AdamW in our class}\label{app:adamw}

Let $\Delta(x)=f(x)-f^\ast$ be the optimality gap at $x$ and $\Delta_0=\Delta(x^0)$
the initial gap. By unbiasedness and bounds~\eqref{eq:grad-gap} and~\eqref{eq:light-tail},
the second moment of the stochastic gradient satisfies
\begin{align*}
 \E\norm{g(x,\xi)}^2
 &=\norm{\nabla f(x)}^2+\E\norm{g(x,\xi)-\nabla f(x)}^2\\
 &\by{\le}{\eqref{eq:grad-gap},\,\eqref{eq:light-tail}}
 \sigma^2+10L_0\Delta(x)+25L_1^2\Delta(x)^2 .
\end{align*}
For the starting point $x^0\in B(x^\ast,R)$, \citet[Lemma~A.2]{rudomanov2026everest} gives
\[
 \Delta_0\le\frac{L_0R^2}{2}\,e^{L_1R}.
\]

\begin{itemize}
\item Assumption~(A2) in \citet[Theorem~3]{kovalev2026generalized} holds with the concave function
\[
 \ell^2(v)=\sigma^2+10L_0\sqrt v+25L_1^2v .
\]
Choosing the parameter
\[
 \alpha^{-1}=\max\biggl\{2,\;\biggl(\frac{16R\,\ell(\varepsilon^2)}{\varepsilon}\biggr)^2\biggr\},
\]
we find that achieving $\E f(\hat x)-f^\ast\le\varepsilon$ requires at most
\begin{align*}
 K
 &=\biggl\lceil\frac1\alpha\log\frac{6\Delta_0^2}{\varepsilon^2}\biggr\rceil\\
 &\le C\Bigl(1+\frac{\sigma^2R^2}{\varepsilon^2}+\frac{L_0R^2}{\varepsilon}+L_1^2R^2\Bigr)
       \Bigl(1+L_1R+\log_+\frac{L_0R^2}{\varepsilon}\Bigr)
\end{align*}
iterations, with one oracle call per iteration. Here $\log_+(t)=\max\{0,\log t\}$
for $t>0$, and we apply the theorem in its range $0<\varepsilon<\Delta_0$.

\item To apply \citet[Corollary~5]{kovalev2026nonsmooth}, split the stochastic gradient
$g=g(x,\xi)$ as $g=v+u$, where
\[
 v=\nabla f(x)\cdot\min\biggl\{1,\;\frac{5L_1\Delta(x)}{\norm{\nabla f(x)}}\biggr\},\qquad
 u=g-v .
\]
Then $\norm v\le 5L_1\Delta(x)$, and~\eqref{eq:grad-gap} bounds the second moment of the remainder $u$ by
\begin{align*}
 \E\norm u^2
 &=\bigl(\norm{\nabla f(x)}-5L_1\Delta(x)\bigr)_+^2+\E\norm{g-\nabla f(x)}^2\\
 &\by{\le}{\eqref{eq:grad-gap}} 25L_0\Delta(x)+\sigma^2 .
\end{align*}
Thus Assumption~4 of that work holds with $\nu=1$ and constants $(\sigma,\,25L_0,\,5L_1)$.
Corollary~5 bounds the number of calls by
\[
 K=\widetilde O\Bigl((L_1R)^4+\frac{L_0R^2}{\varepsilon}+\frac{\sigma^2R^2}{\varepsilon^2}\Bigr),
\]
where the term $(L_1R)^4$ contains the factor
\[
 \log\Bigl(e+\frac{\Delta_0L_1^2}{L_0}\Bigr)\le 1+L_1R .
\]
\end{itemize}
Compared with~\eqref{eq:intro-main}, both bounds give $L_0R^2/\varepsilon$ in place of
$\sqrt{L_0R^2/\varepsilon}$ and $(L_1R)^3$ or $(L_1R)^4$ in place of $L_1R$.
Both guarantee convergence in expectation, whereas our bound guarantees an
$(\varepsilon,\delta)$-solution.

\endgroup
\end{document}